\documentclass[preprint,11pt]{elsarticle}

\usepackage[margin=1in]{geometry}
\usepackage{amsmath,amssymb,amsthm}
\usepackage{enumitem}
\usepackage{tikz}
\usepackage{booktabs}
\usepackage{hyperref}
\usetikzlibrary{arrows.meta,positioning,bending,calc}
\hypersetup{colorlinks=true,linkcolor=blue!50!black,citecolor=blue!50!black,urlcolor=blue!50!black}

\numberwithin{equation}{section}
\newtheorem{theorem}[equation]{Theorem}
\newtheorem{proposition}[equation]{Proposition}
\newtheorem{lemma}[equation]{Lemma}
\newtheorem{corollary}[equation]{Corollary}
\newtheorem{definition}[equation]{Definition}
\newtheorem{remark}[equation]{Remark}

\newtheorem{fact}[equation]{Fact}

\newcommand{\Aut}{\operatorname{Aut}}

\newcommand{\MM}{\mathcal{M}}
\newcommand{\QQ}{\mathbb{Q}}
\newcommand{\ZZ}{\mathbb{Z}}

\newcommand{\CC}{\mathbb{C}}
\newcommand{\PP}{\mathbb{P}}

\newcommand{\HH}{\mathcal{H}}

\newcommand{\rank}{\operatorname{rank}}

\newcommand{\N}{\mathcal N}
\newcommand{\R}{\mathbb R}

\makeatletter
\def\ps@pprintTitle{%
  \let\@oddhead\@empty
  \let\@evenhead\@empty
  \def\@oddfoot{\reset@font\hfil\thepage\hfil}%
  \let\@evenfoot\@oddfoot}
\makeatother

\begin{document}

\begin{frontmatter}

\title{Face-Constraint Independence, a Hall Criterion, and the
Combinatorial Immersion $C_{g-1}\hookrightarrow C_g$ for
Hyperelliptic Surfaces of Arbitrary Genus}

\author{Armando Rodado Amaris}
\ead{armando@rodadolab.com}
\affiliation{organization={Centre for Quantum Software and Information, University of Technology Sydney},
  city={Sydney},
  state={NSW},
  country={Australia}}

\begin{abstract}
We extend the Delaunay realizability theory of hyperelliptic Riemann
surfaces, developed in genus two in the author's thesis and in
companion papers, to every genus $g\ge2$. The Weierstrass points of a
hyperelliptic surface of genus $g$ give a Delaunay decomposition of
the quotient sphere, which has $2g+2$ cone points of angle $\pi$; it is
dual to a planar graph $G$, and its realizability is governed by
Springborn's circle-pattern system. We prove: (i) the face
inequalities of this system follow from the vertex equations and
positivity, by one Euler-characteristic argument valid in every genus
and at every level of degeneracy; (ii) hence $G$ is realizable if and
only if its dual triangulation has a strictly positive fractional
perfect matching, which by Berge's theorem on regularizable graphs is
a strict Hall condition, with a bipartite exception exactly at the
degenerate levels where all vertex degrees are even; (iii) a realization theorem identifying the
solutions with the Delaunay decompositions of hyperelliptic surfaces
with respect to their Weierstrass points, and a homeomorphism between
the solution polytope and the realization space; (iv) a combinatorial
immersion $C_{g-1}\to C_g$ by chord insertion, with an exact
criterion, through a demand-weighted Hall theorem, for which chords
lift a realizable solution; and (v) a parity criterion for one-step
vertex expansions: the graphs with no realizable expansion are exactly
the realizable $4$-regular ones, which generalizes the exceptional
graph $CE(160)$ of the thesis. A computation of the resulting cell
decomposition of the hyperelliptic locus in genus $2$ and $3$ recovers
the orbifold Euler characteristics $-1/240$ and $-1/672$ and the
rational cohomology. The genus-$2$ and genus-$3$ instances of the
counting lemma and of the Hall criterion are verified in Lean~4.
\end{abstract}

\begin{keyword}
hyperelliptic Riemann surface \sep Weierstrass points \sep Delaunay
decomposition \sep circle pattern \sep moduli space \sep fractional
perfect matching \sep regularizable graph \sep Hall's theorem \sep
formal verification
\MSC[2020] 30F60 \sep 32G15 \sep 14H45 \sep 52C26 \sep 05C70 \sep 05C10
\end{keyword}

\end{frontmatter}

\section{Introduction}\label{sec:intro}

A hyperelliptic Riemann surface $X$ of genus $g\ge2$, with its
hyperbolic metric, is a branched double cover of a hyperbolic sphere
$O=X/\tau$ with $2g+2$ cone points of angle $\pi$, the images of its
Weierstrass points. The Delaunay decomposition of $O$ with respect to
these cone points is canonical: it involves no choices and no marked
points beyond the Weierstrass points themselves. Grouping surfaces by
the combinatorial type of this decomposition gives a decomposition of
the hyperelliptic locus, which in genus two is the whole moduli space
$\MM_2$. Canonical decompositions of this kind go back to Penner and to
Bowditch and Epstein for punctured
surfaces~\cite{Penner1987,BowditchEpstein1988}; Delaunay
decompositions of hyperbolic surfaces were characterized through
Rivin's angle coordinates by Rivin and
Leibon~\cite{Rivin1996,Leibon2002}, and circle patterns with prescribed
intersection angles by Springborn~\cite{Springborn2003} and Bobenko and
Springborn~\cite{BobenkoSpringborn2004}. Using Weierstrass points for
closed surfaces answers a suggestion of Sullivan~\cite{CTQM}, who
proposed them as a substitute for distinguished points.

In genus two this programme was carried out in the author's
thesis~\cite{Thesis}. The dual graph $G$ of the decomposition is a
planar graph with six faces; the thesis determines which graphs are
realizable through a linear system $L^\circ(G)$ in the intersection
angles, consisting of vertex equations, positivity and Springborn's
face inequalities. The companion papers revisit the
combinatorics~\cite{Paper1}, the linear
systems~\cite{Paper2}, a compactification~\cite{Paper3} and
higher genus~\cite{Paper4}, and An, Chen, Irmer and Schmutz
Schaller~\cite{ACIS} have computed the whole genus-two decomposition,
with its gluing maps and a bordification, from the same framework.

Two questions are left open in general. The first is
\emph{face-constraint independence}: the thesis proves that the face
inequalities are implied by the rest of the system for the ten generic
genus-two graphs~\cite[Prop.~5.15]{Thesis}, by an inspection argument
specific to that short list, and extends it to every genus-two graph
\cite[Prop.~6.6]{Thesis} by a lifting argument~\cite[Lemma~6.10]{Thesis}
with one named exception, $CE(160)$. The second is a
combinatorial description of realizability that does not require
solving a linear program.

This paper answers both questions in every genus, and goes further.
A topological counting lemma (Lemma~\ref{lem:top}) replaces the
inequality bookkeeping of the thesis by an Euler-characteristic
argument and proves independence in closed form, at every genus and
every level of degeneracy (Theorems~\ref{thm:indep}
and~\ref{thm:deeper}). Realizability then becomes the existence of a
strictly positive fractional perfect matching of the dual
triangulation, and Berge's characterization of regularizable
graphs~\cite{Berge1978} turns this into a Hall-type condition on
independent sets (Theorems~\ref{thm:hall} and~\ref{thm:hall2}). We
construct a combinatorial map $C_{g-1}\to C_g$, the natural
genus-increasing move on Delaunay graphs, and characterize exactly
when it carries a realizable solution to a realizable one, through a
demand-weighted form of the same theorem (Theorem~\ref{thm:demand}).
Finally we identify the graphs admitting no realizable one-step vertex
expansion, which explains the exception $CE(160)$ and finds a
second one in genus two, missing from the thesis's list of graphs.

Section~\ref{sec:setting} fixes the combinatorial setting: CE-graphs,
their duals, contractions and the system $L^\circ$.
Sections~\ref{sec:indep} and~\ref{sec:deeper} prove independence at
the generic level and at every level of degeneracy.
Section~\ref{sec:real} proves the genus-$g$ realization theorem, which
identifies solvability of $L^\circ$ with realizability by a
hyperelliptic surface. Section~\ref{sec:hall} gives the Hall criterion,
and Section~\ref{sec:lift} treats chord insertions and the immersion
$C_{g-1}\to C_g$. Section~\ref{sec:expand} identifies the
vertex-expansion exceptions, and Section~\ref{sec:continuity} proves
that the realization map is a homeomorphism.
Section~\ref{sec:verify} checks the resulting cell decomposition
globally: for $g=2,3$ it recovers the orbifold Euler characteristic and
the rational cohomology of the hyperelliptic locus.
Section~\ref{sec:lean} describes the Lean formalization of the finite
instances, and Section~\ref{sec:num} collects the numerical checks and
open questions.

\section{Combinatorial setting}\label{sec:setting}

\subsection{Graphs and their duals}

All graphs in this paper may have loops and multiple edges. A graph
embedded in the sphere $S^2$ is \emph{cellular} if it is connected; its
faces are then open discs. A loop is counted twice in the degree of its
vertex, and the \emph{length} of a face is the number of edge-sides on
its boundary walk.

\begin{definition}[CE-graphs]\label{def:ce}
A \emph{CE-graph} is a connected graph $H$ embedded in $S^2$ in which
every vertex has degree at least $3$ and no face has length $1$ (no
\emph{monogon}). It is \emph{generic} if it is trivalent. Two CE-graphs
are identified if an orientation-preserving homeomorphism of $S^2$
carries one onto the other. For $g\ge1$ let $C_g$ be the set of generic
CE-graphs with $2g+2$ faces.
\end{definition}

A trivalent graph has a monogon if and only if it has a loop, because a
loop at a trivalent vertex bounds a face whose only side is the loop.
By Euler's formula, a graph $G\in C_g$ has $V=4g$ vertices, $E=6g$
edges and $F=2g+2$ faces.

\begin{definition}[dual cell decomposition]\label{def:dual}
Let $H$ be a CE-graph. Its \emph{dual} $T_H$ is the cell decomposition
of $S^2$ with one vertex in each face of $H$, one edge $e^*$ crossing
each edge $e$ of $H$, and one cell around each vertex of $H$. The cell
dual to a vertex $v$ is a polygon with $\deg v\ge3$ sides. We write
$\Gamma_H$ for the $1$-skeleton of $T_H$, and $A_H$ for its
vertex--edge incidence matrix, a loop contributing $2$ to its vertex's
row. We identify the edges of $H$ with those of $T_H$ and of
$\Gamma_H$, and write simply $e$ for both.
\end{definition}

A bridge of $H$ borders the same face on both sides and so gives a loop
of $\Gamma_H$; two faces of $H$ sharing several edges give parallel
edges of $\Gamma_H$. Since $H$ has no monogon, every vertex of
$\Gamma_H$ has degree at least $2$. If $G$ is generic, $T=T_G$ is a
triangulation (possibly with loops and multiple edges), each edge of
$T$ borders two distinct triangles (since $G$ has no loops), and
$\Gamma_G$ is not bipartite, because the boundary of a triangle is a
closed walk of odd length.

\begin{definition}[contraction and generation]\label{def:contraction}
Let $G$ be generic and let $Z$ be a set of edges of $G$ forming a
forest, such that no edge outside $Z$ joins two vertices of the same
component of $Z$. Contracting the edges of $Z$ gives the graph
$H=G/Z$; it is a CE-graph, and $|Z|$ is its \emph{generation}.
\end{definition}

The condition on $Z$ is exactly that $H$ has no loops, and so no
monogons. Each face of $H$ is the corresponding face of $G$ with the
edges of $Z$ removed from its boundary, and $T_H$ is $T_G$ with the
edges of $Z$ deleted; its cells are the unions of the triangles of
$T_G$ glued along $Z$. Every CE-graph $H$ arises this way: expand each
vertex of degree $d\ge4$ into a trivalent plane tree with $d$ leaves.
The resulting $G$ has no monogons, because each of its faces has at
least as many sides as the corresponding face of $H$.

\subsection{The realization system}

The following system is the one of~\cite[\S4.3--4.4, (4.4)]{Thesis},
written for an arbitrary CE-graph. Its unknowns are the exterior
intersection angles $\theta^*_e\in(0,\pi)$ of a circle pattern, one
for each edge $e$ of $H$ (Section~\ref{sec:real} explains the
geometry); we write $\psi_e=\pi-\theta^*_e$.

\begin{definition}[the system $L^\circ(H)$]\label{def:system}
Let $H$ be a CE-graph. The system $L^\circ(H)$ in the unknowns
$\psi\in\R^{E(H)}$ consists of
\begin{enumerate}
\item[(E)] the \emph{vertex equations}: for every face $f$ of $H$,
$\sum_{e\in\partial f}\psi_e=\pi$, an edge being counted once for each
of its sides on $f$ (a bridge twice); equivalently $A_H\psi=\pi\mathbf
1$;
\item[(P)] the \emph{bounds} $0<\psi_e<\pi$;
\item[(S)] the \emph{face inequalities}: for every nonempty set $S$ of
vertices of $H$ (cells of $T_H$), with $E(S)$ the set of edges
incident to $S$,
\[
D_H(S):=\bigl(|E(S)|-|S|\bigr)\pi-\sum_{e\in E(S)}\psi_e>0 .
\]
\end{enumerate}
We write $P^\circ(H)$ for the set of solutions of $L^\circ(H)$ and
$\overline P(H)=\{\psi\ge0:\ \text{(E)}\}$ for the closed polytope
of the vertex equations. $H$ is \emph{realizable} if
$P^\circ(H)\ne\emptyset$. For generic $G$ we write $D(S)=D_G(S)$.
\end{definition}

In the variables $\theta^*$, (S) reads $\pi|S|<\sum_{e\in E(S)}\theta^*_e$,
which is Springborn's condition (Section~\ref{sec:real}); with
$x=\psi/\pi$ it is the inequality $|S|<\sum_{e\in E(S)}(1-x_e)$
of~\cite[Section~7.5]{Paper1}. In the thesis a graph is called
Delaunay-realizable when $L^\circ$ is solvable;
Theorem~\ref{thm:realization} shows that this is equivalent to
geometric realizability in every genus.

If $\psi>0$ satisfies (E), then $\psi_e<\pi$ automatically, because
every face of a CE-graph has at least two sides. So (P) reduces to
$\psi>0$.

\begin{definition}[independent sets]\label{def:indep}
Let $\Gamma$ be a graph. A set $I$ of vertices is \emph{independent} if
no edge, loops included, has all its ends in $I$, and $\N(I)$ denotes
the set of vertices joined to $I$ by an edge. A \emph{fractional
perfect matching} of $\Gamma$ is a vector $x\in\R^{E(\Gamma)}_{\ge0}$
with $A x=\mathbf 1$, where $A$ is the incidence matrix (a loop counting
twice); it is \emph{positive} if $x>0$. A graph with a positive
fractional perfect matching is called \emph{regularizable}.
\end{definition}

With $x=\psi/\pi$, the vertex equations (E) of $H$ say that $x$ is a
fractional perfect matching of $\Gamma_H$.

\subsection{The prism}

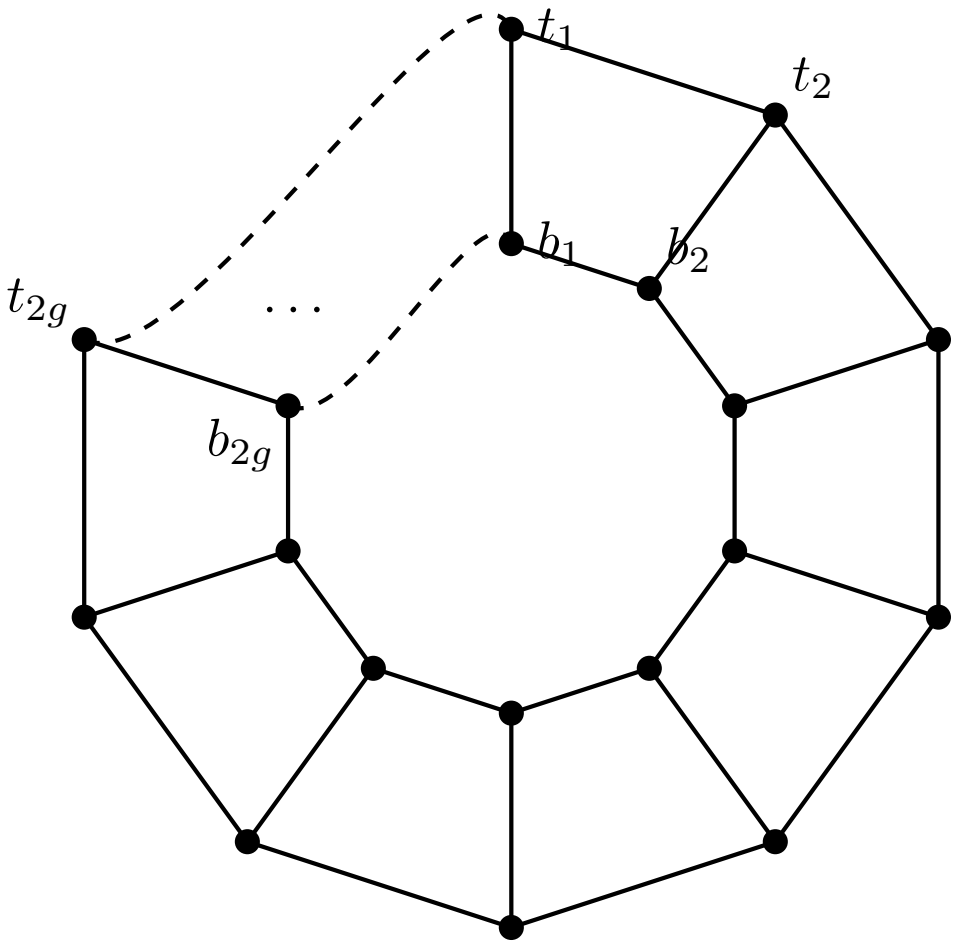
\begin{figure}[htbp]
\centering
\begin{tikzpicture}[scale=1.35, every node/.style={font=\small}]
  \def\Router{2.2}
  \def\Rinner{1.15}
  \foreach \i in {0,...,8} {
    \pgfmathsetmacro{\ang}{90 - \i*36}
    \coordinate (O\i) at (\ang:\Router);
    \coordinate (I\i) at (\ang:\Rinner);
  }
  \foreach \i [count=\j from 1] in {0,...,7} { \draw[thick] (O\i) -- (O\j); }
  \foreach \i [count=\j from 1] in {0,...,7} { \draw[thick] (I\i) -- (I\j); }
  \foreach \i in {0,...,8} { \draw[thick] (O\i) -- (I\i); }
  \foreach \i in {0,...,8} { \filldraw (O\i) circle (1.6pt); \filldraw (I\i) circle (1.6pt); }
  \draw[thick, dashed] (O8) .. controls +(-25:0.55) and +(115:0.55) .. (O0);
  \draw[thick, dashed] (I8) .. controls +(-25:0.35) and +(115:0.35) .. (I0);
  \node at ($(O8)!0.5!(O0)+(0,-0.62)$) {$\cdots$};
  \node[right=1pt] at (O0) {$t_1$};
  \node[above right=-1pt] at (O1) {$t_2$};
  \node[right=1pt] at (I0) {$b_1$};
  \node[above right=-1pt] at (I1) {$b_2$};
  \node[above left=-2pt] at (O8) {$t_{2g}$};
  \node[below left=-2pt] at (I8) {$b_{2g}$};
\end{tikzpicture}
\caption{The $2g$-prism $P_g$: two $2g$-cycles $t_1\cdots t_{2g}$
(outer) and $b_1\cdots b_{2g}$ (inner), joined by the rungs $t_ib_i$.
Its faces are the two $2g$-gons and the $2g$ squares
$t_it_{i+1}b_{i+1}b_i$; the dashed edges and the dots indicate that the
squares continue all the way around. It is realizable for every $g$
(Corollary~\ref{cor:prism}).}
\label{fig:prism}
\end{figure}

The $2g$-prism $P_g$ (Figure~\ref{fig:prism}) lies in $C_g$; its dual
is the bipyramid over a $2g$-gon. For $g=2$ and $g=3$ every graph of
$C_g$ is reached from $P_g$ by Whitehead moves (diagonal flips of the
dual) that stay in $C_g$: for $g=2$ this is~\cite[Theorem~8.1]{Paper1},
and for $g=3$ we checked it on the $862$ graphs of $C_3$
(Section~\ref{sec:verify}). Nothing below depends on this.

\section{Independence of the face constraints}\label{sec:indep}

Let $G$ be a generic CE-graph with $F$ faces and dual triangulation $T$. For a
nonempty set $S$ of vertices of $G$, that is, of triangles of $T$, let
$K=K(S)\subseteq T$ be the subcomplex formed by the closed triangles in
$S$, with $V_K$ vertices, $E(K)$ edges and Euler characteristic
$\chi=\chi(K)$. The edges of $K$ are exactly the edges incident to $S$,
so $|E(S)|=E(K)$, and $\chi=V_K-E(K)+|S|$. Hence
\begin{equation}\label{eq:euler}
|E(S)|-|S|=V_K-\chi .
\end{equation}

\begin{lemma}[counting lemma]\label{lem:top}
If $K\ne T$ then $V_K-2\chi\ge1$. If $K=T$ then $V_K-2\chi=F-4$.
\end{lemma}
\begin{proof}
The case $K=T$ is Euler's formula, $\chi(T)=2$ and $V_K=F$. Let $K\ne T$,
and let $K_1,\dots,K_c$ be its connected components, with $V_i$
vertices, $E_i$ edges and $F_i$ triangles. Every edge of $T$ borders
exactly two triangles, and the triangles of $T$ form a connected
surface, so a $2$-cycle supported on fewer than all triangles vanishes.
Hence $H_2(K_i)=0$ and $\chi_i=1-b_1(K_i)\le1$. We show $2\chi_i<V_i$.

If $V_i\ge3$ this is $2\chi_i\le2<3$. Every triangle has three distinct
sides and every edge lies in at most two triangles, so $E_i\ge3$ and
$3F_i\le2E_i$. If $V_i=1$, then $\chi_i=1-E_i+F_i\le1-F_i/2$, so
$\chi_i\le0$. If $V_i=2$ and $\chi_i=1$, then $E_i=F_i+1$; the
inequality $3F_i\le2E_i$ gives $F_i\le2$, and $E_i\ge3$ gives $F_i\ge2$.
So $F_i=2$, $E_i=3$ and $3F_i=2E_i$: every edge of $K_i$ borders two
triangles of $K_i$. The set of triangles of $K_i$ is then closed under
adjacency, hence is all of $T$ by connectivity, a contradiction. So
$2\chi_i<V_i$ in all cases, and summing over the components, which are
vertex-disjoint, gives $2\chi<V_K$.
\end{proof}

\begin{theorem}[independence]\label{thm:indep}
Let $G$ be a generic CE-graph with $F\ge5$ faces. If
$\psi\in\R^{E}_{\ge0}$ satisfies the vertex equations (E), then
$D(S)\ge\pi/2$ for every nonempty set $S$ of vertices of $G$. In
particular (S) follows from (E) and (P), and $G$ is realizable if and
only if (E) has a solution $\psi>0$.
\end{theorem}
\begin{proof}
Sum the vertex equations over the vertices of $K=K(S)$. Every edge of
$K$ has both ends in $V(K)$, so
\[
2\sum_{e\in E(K)}\psi_e+W=\pi V_K,
\]
where $W\ge0$ is the sum of $\psi_e$ over the ends at $V(K)$ of edges
not in $K$. By~\eqref{eq:euler},
\[
D(S)=\pi(V_K-\chi)-\tfrac12(\pi V_K-W)=\tfrac12\bigl[W+\pi(V_K-2\chi)\bigr]\ge\tfrac\pi2
\]
by Lemma~\ref{lem:top}; when $S$ is the set of all vertices, $W=0$ and
$D(S)=\pi(F-4)/2\ge\pi/2$ since $F\ge5$.
\end{proof}

\begin{remark}
The thesis proves that (S) follows from (E) and (P) for the ten
realizable generic graphs of genus $2$~\cite[Prop.~5.15]{Thesis}, by
bounding the missing edges with $\theta^*<\pi$ and the global identity
$\sum\theta^*=9\pi$, and by inspection for sets of one to three
triangles. The argument above uses only the vertex equations at the
vertices of $K$, and holds for every generic graph, with bigons and
bridges. The bound $\pi/2$ is attained when $W=0$ and $V_K-2\chi=1$.
\end{remark}

\section{Deeper levels}\label{sec:deeper}

Let $H=G/Z$ be as in Definition~\ref{def:contraction}. The unknowns of
$L^\circ(H)$ are the $\psi_e$ with $e\in E(G)\setminus Z$.

\begin{lemma}[deeper levels are faces of the closed generic polytope]\label{lem:face}
Extending $\psi\in\overline P(H)$ by $\psi_e=0$ for $e\in Z$ gives a
point of $\overline P(G)$, and every point of $\overline P(G)$ that
vanishes on $Z$ arises in this way.
\end{lemma}
\begin{proof}
The faces of $G$ and $H$ correspond, and an edge of $Z$ contributes $0$
to the equation of each face it borders.
\end{proof}

\begin{lemma}[contraction identity]\label{lem:contr}
Let $S'$ be a nonempty set of vertices of $H$, and let $S\subseteq V(G)$
be the union of the corresponding components of $Z$ (a vertex of $H$
is a component of the forest $Z$, possibly a single vertex). If
$\psi_e=0$ for $e\in Z$, then $D_H(S')=D_G(S)$.
\end{lemma}
\begin{proof}
Every edge of $Z$ incident to $S$ has both ends in $S$; let $Z_S$ be the
set of these edges. The components are trees, so $|S|-|Z_S|=|S'|$. The
edges of $H$ incident to $S'$ are the edges of $G$ incident to $S$ that
are not in $Z$, so $|E_H(S')|=|E_G(S)|-|Z_S|$. Hence
$|E_H(S')|-|S'|=|E_G(S)|-|S|$, and the sums of $\psi$ agree because
$\psi|_Z=0$.
\end{proof}

\begin{theorem}[independence at every level]\label{thm:deeper}
Let $H=G/Z$ with $G\in C_g$, $g\ge2$. Every $\psi\in\overline P(H)$
satisfies $D_H(S')\ge\pi/2$ for every nonempty set $S'$ of vertices of
$H$. In particular $H$ is realizable if and only if (E) has a solution
$\psi>0$.
\end{theorem}
\begin{proof}
Extend $\psi$ by zero (Lemma~\ref{lem:face}). The extension lies in
$\overline P(G)$, and $G$ has $2g+2\ge6$ faces, so
Theorem~\ref{thm:indep} gives $D_G(S)\ge\pi/2$ for all nonempty $S$.
Lemma~\ref{lem:contr} gives $D_H(S')=D_G(S)$.
\end{proof}

\begin{remark}[closed versus open independence]
The proof uses independence in its \emph{closed} form: $D_G(S)>0$ for
every $\psi\ge0$ satisfying (E), which Theorem~\ref{thm:indep} proves
for all generic graphs, realizable or not. The \emph{open} form, for
$\psi>0$ only, as in~\cite[Prop.~5.15]{Thesis}, does not by itself
imply the theorem. First, it is vacuous when $P^\circ(G)$ is empty. Let
$T$ be $K_4$ with a vertex stacked on each of its faces, so $G\in C_3$,
and let $Z$ be the six edges dual to the edges of $K_4$. The four
stacked vertices form an independent set $I$ with $|\N(I)|=4=|I|$, so
$P^\circ(G)=\emptyset$ (Theorem~\ref{thm:hall}); but $H=G/Z$ is the
octahedron graph, whose dual is the cube, and $\psi=\pi/3$ on its twelve
edges solves $L^\circ(H)$. Second, when $P^\circ(G)\ne\emptyset$ and
$\psi$ is a limit of points of $P^\circ(G)$, continuity gives only
$D_G(S)\ge0$, not strict inequality. The thesis overcomes this by
lifting solutions one generation up~\cite[Lemma~6.10]{Thesis};
Section~\ref{sec:expand} discusses that route.
\end{remark}

\section{Realization in genus $g$}\label{sec:real}

\subsection{Hyperelliptic surfaces and their Delaunay decompositions}

Let $g\ge2$ and let $X$ be a closed Riemann surface of genus $g$ with
its hyperbolic metric. A \emph{hyperelliptic involution} of $X$ is an
orientation-preserving isometric involution $\tau$ with
$X/\tau\cong S^2$; when it exists it is unique, and $X$ is called
\emph{hyperelliptic}. Its fixed points are the $2g+2$ \emph{Weierstrass
points} $W$ (by Riemann--Hurwitz, $2-2g=2\cdot2-|W|$), and the quotient
$O=X/\tau$ is a hyperbolic sphere with $2g+2$ cone points of angle
$\pi$, the images of $W$. For $g=2$ every surface is hyperelliptic; for
$g\ge3$ the hyperelliptic surfaces form a locus of real dimension
$4g-2$ in the moduli space $\MM_g$.

Let $\pi_X:\mathbb H^2\to X$ be the universal covering and
$\widetilde W=\pi_X^{-1}(W)$. A closed metric disc in $\mathbb H^2$ is
\emph{empty} if no point of $\widetilde W$ lies in its interior. The
\emph{Delaunay cells} of $\widetilde W$ are the convex hulls of the
sets $\widetilde W\cap\partial B$, for the empty discs $B$ with at
least three points of $\widetilde W$ on their boundary; their edges are
geodesic chords. They form a cell decomposition of $\mathbb H^2$,
invariant under the deck group, and its image $D_X$ in $X$ is the
\emph{Delaunay decomposition} of $X$ with respect to $W$, with vertex
set $W$~\cite{BowditchEpstein1988}. It is canonical, so the isometry
$\tau$ preserves it.

\begin{definition}[realization]\label{def:realized}
Let $H$ be a CE-graph with $2g+2$ faces and $T=T_H$. A hyperelliptic
surface $X$ of genus $g$ \emph{realizes} $T$ (and $H$) if there is an
orientation-preserving homeomorphism $h:O\to S^2$ carrying the cell
decomposition $D_X/\tau$ of $O=X/\tau$ onto $T$. The pair $(X,h)$ is a
\emph{marked realization}.
\end{definition}

\subsection{Circle patterns}

The proof uses one cited input, Springborn's existence and uniqueness
theorem for hyperbolic circle patterns~\cite{Springborn2003} (see
also~\cite{BobenkoSpringborn2004} and~\cite[Theorem~1.10]{Thesis}). We
recall the notion of a pattern in the form we need.

\begin{definition}[hyperbolic circle pattern]\label{def:pattern}
Let $\Sigma$ be a cell decomposition of a closed oriented surface $S$,
with edge set $E$ and face set $F$, and let $\theta^*\in(0,\pi)^E$ and
$\Phi\in(0,\infty)^F$. A \emph{hyperbolic circle pattern of type
$\Sigma$ with intersection angles $\theta^*$ and cone angles $\Phi$} is
given by a radius $r_f>0$ for each face $f$, and consists of the
hyperbolic surface with cone singularities obtained by gluing, for each
edge $e$, a \emph{kite} $K_e$, as follows. If $e$ joins the vertices
$w,w'$ and borders the faces $f,f'$, then $K_e$ is the hyperbolic
quadrilateral with vertices $w,c_f,w',c_{f'}$ formed by two congruent
triangles $(w,c_f,c_{f'})$ and $(w',c_f,c_{f'})$, mirror images in the
segment $c_fc_{f'}$, in which $|wc_f|=r_f$, $|wc_{f'}|=r_{f'}$ and the
angle at $w$ is $\pi-\theta^*_e$. The kites are glued along their sides
$wc_f$ according to the incidences of $\Sigma$, and it is required that
the total angle around each point $c_f$ is $\Phi_f$. The \emph{circles}
of the pattern are the circles of radius $r_f$ about the points $c_f$;
the circles of $f$ and $f'$ meet at $w$ and $w'$ with exterior
intersection angle $\theta^*_e$. The cone angle at a vertex $w$ is the
sum of the angles $\pi-\theta^*_e$ over the ends at $w$ of edges $e$.
\end{definition}

\begin{theorem}[Springborn]\label{thm:sp}
A hyperbolic circle pattern of type $\Sigma$ with intersection angles
$\theta^*$ and cone angles $\Phi$ exists if and only if
\[
\sum_{f\in F'}\Phi_f<\sum_{e\in E'}2\theta^*_e
\]
for every nonempty set $F'$ of faces, where $E'$ is the set of edges
incident to faces in $F'$. If it exists, it is unique up to isometry.
\end{theorem}

We use it with $\Sigma=T$ and $\Phi_f=2\pi$ for every cell, so that the
points $c_f$ are smooth; then the condition is (S), and the cone angle
at a vertex is $\sum\psi_e$, so the vertex equations (E) say that every
vertex is a cone point of angle $\pi$. Besides Theorem~\ref{thm:sp} only
elementary hyperbolic geometry is used, in the Klein model, in which
geodesics are straight segments.

\subsection{From surfaces to solutions}

\begin{lemma}\label{lem:quot}
Let $X$ be hyperelliptic. Then $\tau$ acts freely on the cells and
edges of $D_X$, and $T_X:=D_X/\tau$ is a cell decomposition of $O$ with
vertex set $W/\tau$, whose cells contain no cone point in their
interior.
\end{lemma}
\begin{proof}
$\tau$ preserves $D_X$. If a cell $C$ satisfied $\tau(C)=C$, then $\tau$
would fix the centre of its empty disc, which would then be a
Weierstrass point in the interior of an empty disc. If an edge $e$ from
$a$ to $b$ satisfied $\tau(e)=e$: for $a\ne b$, $\tau$ would fix the
endpoint $a$ and preserve the direction of $e$ there, so it would be
the identity near $a$, impossible since its fixed points are isolated;
for $a=b$ it would reverse the loop and fix its midpoint, which would
then be a Weierstrass point in the interior of a chord, inside the open
empty disc. So $\tau$ acts freely on cells and edges, and the quotient
is a cell decomposition with the stated vertices.
\end{proof}

\begin{lemma}[vertex equations]\label{lem:vertex}
Let $X$ be hyperelliptic, let $f,f'$ be the cells of $T_X$ on the two
sides of an edge $e$, and let $c_f,c_{f'}$ be the centres of their
empty discs. Let $\psi_e$ be the angle at an endpoint of $e$ between
the geodesics to $c_f$ and $c_{f'}$; it is the same at both endpoints,
by the symmetry of the two isosceles triangles in the segment
$c_fc_{f'}$. Then $\psi_e\in(0,\pi)$, and at every vertex $w$ of $T_X$
the angles $\psi_e$, one for each end of an edge at $w$, sum to $\pi$.
\end{lemma}
\begin{proof}
Lift to $\mathbb H^2$ at a lift $\tilde w$ of $w$. The Voronoi cell of
$\tilde w$ with respect to $\widetilde W$ is a convex polygon containing
$\tilde w$ in its interior; its vertices $c_1,\dots,c_k$, in cyclic
order, are the centres of the empty discs of the Delaunay cells at
$\tilde w$. So the triangles $(\tilde w,c_{i-1},c_i)$ fill the full
angle at $\tilde w$:
$\sum_{i=1}^k\angle(c_{i-1}\tilde wc_i)=2\pi$. Two consecutive centres
are distinct (otherwise the two cells would be one Delaunay cell), and
both are equidistant from $\tilde w$ and from the other endpoint of the
edge between them, so $\tilde w$, $c_{i-1}$, $c_i$ are not collinear and
each angle lies in $(0,\pi)$. The lift of $\tau$ fixing $\tilde w$ is the
rotation by $\pi$ about $\tilde w$, which maps the $i$-th angle to the
$(i+k/2)$-th. So $k$ is even, and the $k/2$ angles at the edge-ends of
$w$ in $T_X$ sum to $\pi$.
\end{proof}

\subsection{From solutions to surfaces}

\begin{lemma}[Voronoi fans are convex]\label{lem:convex}
Let $H$ be a CE-graph with $2g+2$ faces, $T=T_H$, and take a hyperbolic
circle pattern of type $T$ with intersection angles $\theta^*$ and cone
angles $\Phi_f=2\pi$, in which every vertex is a cone point of angle
$\pi$. Let $X$ be the branched double cover of the pattern surface over
the vertices, lift to $\mathbb H^2$, and let $\tilde w$ be a lift of a
vertex $w$. Let $e_1,\dots,e_k$ be the edges at $\tilde w$ in cyclic
order, $f_i$ the cell between $e_i$ and $e_{i+1}$, and $c_i=c_{f_i}$.
Then the triangles $\Delta_i=(\tilde w,c_{i-1},c_i)$ fit together
around $\tilde w$ into a convex polygon $V_{\tilde w}$ with vertices
$c_1,\dots,c_k$, containing $\tilde w$ in its interior.
\end{lemma}
\begin{proof}
\emph{The fan.} $\Delta_i$ is the half of the kite of $e_i$ containing
$\tilde w$; it is a nondegenerate triangle with sides $r_{f_{i-1}}$,
$r_{f_i}$ at $\tilde w$ and angle $\psi_{e_i}=\pi-\theta^*_{e_i}\in(0,\pi)$
there. The angles $\psi_{e_i}$ sum to the total angle $2\pi$ at
$\tilde w$ in $X$. Placing $\Delta_1,\dots,\Delta_k$ consecutively about
$\tilde w$, the rays $\tilde wc_i$ turn once around $\tilde w$, so
$V_{\tilde w}=\bigcup\Delta_i$ is a polygon, star-shaped about
$\tilde w$, with $\tilde w$ in its interior.

\emph{The angle at a vertex of the fan.} Fix a cell $f$, with edges
$g_1,\dots,g_s$ in cyclic order ($s\ge3$), and let $\kappa_j\in(0,2\pi)$
be the angle at $c_f$ of the kite of $g_j$, the sum of the angles at
$c_f$ of its two triangles, each $\kappa_j/2\in(0,\pi)$. Near $c_f$ the
surface is the union of these kites, so $\Phi_f=2\pi$ reads
\[
\sum_{j=1}^s\kappa_j=2\pi. \tag{$\star$}
\]
Let $w$ be the vertex of $f$ between $g_{j-1}$ and $g_j$. The angle of
$V_{\tilde w}$ at $c_f$ is formed by the two triangles of the fan that
contain $c_f$, namely the halves of the kites of $g_{j-1}$ and $g_j$
with apex $\tilde w$; they lie on opposite sides of the segment
$[c_f,\tilde w]$, so the interior angle of $V_{\tilde w}$ at $c_f$ is
$\gamma=(\kappa_{j-1}+\kappa_j)/2$. Since $s\ge3$, a further positive
$\kappa_i$ occurs in $(\star)$, so $\kappa_{j-1}+\kappa_j<2\pi$, that is,
$\gamma<\pi$.

\emph{Convexity.} In the Klein model $V_{\tilde w}$ is a simple
Euclidean polygon, and an interior angle is less than $\pi$ in the
hyperbolic metric if and only if it is in the Euclidean one, since both
say on which side of the line through the previous vertex the next
vertex lies. A simple polygon all of whose interior angles lie in
$(0,\pi)$ is convex.
\end{proof}

\begin{remark}
No case distinction on the position of $c_f$ is needed. If $c_f$ lies
inside the cell, every $\kappa_j<\pi$; if it lies on a side, that side
has $\kappa_j=\pi$; if it lies outside, exactly one side, the one
beyond which the centre lies, has $\kappa_j>\pi$, and still
$\kappa_j/2<\pi$. In every case $(\star)$ forces $\gamma<\pi$. The
classical argument through the right triangles $(w,m_j,c_f)$, with
$m_j$ the midpoints of the sides of $f$ at $w$, breaks down when $c_f$
lies outside the cell, as it does for every obtuse triangle.
\end{remark}

\begin{lemma}[incidence rank]\label{lem:rank}
Let $\Gamma$ be a connected graph with incidence matrix $A$ (a loop
counting twice). Then $\rank A=|V(\Gamma)|$ if $\Gamma$ has a loop or an
odd cycle, and $\rank A=|V(\Gamma)|-1$ if $\Gamma$ is bipartite.
\end{lemma}
\begin{proof}
A vector $y$ with $y^TA=0$ satisfies $y_u+y_v=0$ for every edge $uv$
and $y_v=0$ for every loop at $v$. On a connected graph this forces $y$
to be constant up to sign alternation along edges: $y=0$ if there is a
loop or an odd cycle, and $y$ a multiple of $\pm1$ on the two colour
classes if $\Gamma$ is bipartite.
\end{proof}

\begin{theorem}[realization in genus $g$]\label{thm:realization}
Let $g\ge2$ and let $H$ be a CE-graph with $2g+2$ faces, $T=T_H$. The
following are equivalent:
\begin{enumerate}
\item[(a)] $T$ is realized by a hyperelliptic surface of genus $g$;
\item[(b)] $H$ is realizable, that is, $L^\circ(H)$ is solvable;
\item[(c)] the vertex equations (E) have a solution $\psi>0$.
\end{enumerate}
Marked realizations $(X,h)$ of $T$, up to isometries compatible with the
markings, correspond bijectively to the points of $P^\circ(H)$;
realizations up to isometry correspond to the points of $P^\circ(H)$
modulo the group $\Aut^+(T)$ of orientation-preserving automorphisms of
$T$. The set $P^\circ(H)$ is a relatively open convex polytope of
dimension $|E(H)|-\rank A_H$, which is $4g-2$ when $H$ is generic.
\end{theorem}
\begin{proof}
(b)$\Leftrightarrow$(c). This is Theorem~\ref{thm:deeper}, with
Theorem~\ref{thm:indep} for generic $H$.

(a)$\Rightarrow$(b). Let $X$ realize $T$, so $T_X\cong T$
(Lemma~\ref{lem:quot}). The circles bounding the empty discs of the
cells of $T_X$, with their centres $c_f$, form a hyperbolic circle
pattern of type $T$ on $O$: the kite of an edge $e=ww'$ is the
quadrilateral with vertices $w,c_f,w',c_{f'}$, made of the triangles
$(w,c_f,c_{f'})$ and $(w',c_f,c_{f'})$, and its angle at $w$ is $\psi_e=\pi-\theta^*_e$
(Lemma~\ref{lem:vertex}). The centres are not cone points, so
$\Phi_f=2\pi$. By Lemma~\ref{lem:vertex} the angles satisfy (E) and
(P), and by Theorem~\ref{thm:sp} (necessity) they satisfy (S), which is
its inequality for $\Phi\equiv2\pi$.

(b)$\Rightarrow$(a). Let $\psi\in P^\circ(H)$ and $\theta^*=\pi-\psi$.
By Theorem~\ref{thm:sp} there is a hyperbolic circle pattern of type
$T$ with intersection angles $\theta^*$ and $\Phi\equiv2\pi$, on a
sphere $O$ with cone angle $\pi$ at each of the $2g+2$ vertices. Since
$2g+2$ is even there is a double cover $X\to O$ branched exactly over
the vertices: send each loop around a vertex to $1\in\ZZ/2$, which is
consistent because the product of these loops is trivial. The
pulled-back metric is smooth and hyperbolic, and
$\chi(X)=2\cdot2-(2g+2)=2-2g$, so $X$ has genus $g$; the deck
involution $\tau$ has $2g+2$ fixed points and quotient $S^2$, so it is
the hyperelliptic involution, and its fixed points are the preimages of
the vertices. Each cell and each edge of $T$ lifts to two, giving a
$\tau$-invariant cell decomposition $\widetilde D$ of $X$ with vertex
set $W$.

It remains to see that $\widetilde D=D_X$. By Lemma~\ref{lem:convex},
around each lift $\tilde w$ of a vertex the fan $V_{\tilde w}$ is a
convex polygon, and these polygons tile $\mathbb H^2$, since the kites
tile the pattern surface. Each side $[c_{i-1},c_i]$ of $V_{\tilde w}$
lies on the perpendicular bisector of $\tilde w$ and the neighbouring
site $\tilde w_i$ across $e_i$, because $c_{i-1}$ and $c_i$ are
equidistant from the two endpoints of $e_i$. So for $y\in V_{\tilde w}$
we have $d(y,\tilde w)\le d(y,b)$ for every neighbouring site $b$. Let
$y\in V_{\tilde w}$ and let $s$ be any site. Along the geodesic
$\gamma$ from $y$ to $s$, let $\varphi(t)$ be the distance from
$\gamma(t)$ to the site of a tile containing $\gamma(t)$. This is well
defined and continuous, because on a common side of two tiles the two
distances agree; on each tile it is a distance function, hence
$1$-Lipschitz; and it vanishes at $s$. Hence
$d(y,\tilde w)=\varphi(0)\le d(y,s)$: $V_{\tilde w}$ is the Voronoi cell
of $\tilde w$. Consequently every centre $c_f$ is at distance $r_f$ from
the vertices of $f$, and no site is closer, so the discs of the pattern
are empty, and the cells of $\widetilde D$ are Delaunay cells. Thus
$\widetilde D=D_X$, and $X$ realizes $T$.

\emph{The correspondence.} A marked realization $(X,h)$ gives, by
(a)$\Rightarrow$(b), a point $\psi(X)\in P^\circ(H)$, indexed by the
edges of $T$ through $h$; it depends only on the isometry class of
$(X,h)$. Conversely, by uniqueness in Theorem~\ref{thm:sp}, the pattern,
and hence $(X,h)$, is determined up to isometry by $\psi$. Changing $h$
by an automorphism of $T$ permutes the coordinates of $\psi$, which
gives the statement for unmarked realizations. Finally, $P^\circ(H)$ is
the intersection of the affine space $\{A_H\psi=\pi\mathbf 1\}$ with
the open orthant (Theorem~\ref{thm:deeper}), so if it is nonempty it
has dimension $|E(H)|-\rank A_H$. Since $\Gamma_H$ is connected,
$\rank A_H$ is $2g+2$ if $\Gamma_H$ is not bipartite and $2g+1$ if it
is (Lemma~\ref{lem:rank}). For generic $H$ this gives
$6g-(2g+2)=4g-2$.
\end{proof}

\begin{corollary}[the prism]\label{cor:prism}
For every $g\ge2$ the prism $P_g$ is realizable, with $\psi=\pi/(2g)$ on
the edges of the two $2g$-cycles and $\psi=\pi/2-\pi/(2g)$ on the rungs.
\end{corollary}
\begin{proof}
These values are positive. Each $2g$-gonal face has $2g$ cycle edges,
with sum $\pi$, and each square face has two cycle edges and two rungs,
with sum $2\pi/(2g)+2(\pi/2-\pi/(2g))=\pi$. Apply
Theorem~\ref{thm:realization}.
\end{proof}

\begin{remark}[dimension at deeper levels]
For $H=G/Z$ with $G\in C_g$ and $|Z|=k$, Theorem~\ref{thm:realization}
gives $\dim P^\circ(H)=(6g-k)-\rank A_H$. This is $4g-2-k$ when
$\Gamma_H$ is not bipartite, and $4g-1-k$ when it is, which happens
exactly when all vertices of $H$ have even degree (a connected plane
graph is bipartite if and only if all its faces have even length, and
the cell of $T_H$ dual to $v$ has $\deg v$ sides). In the even case the
$k$ cocircularity conditions are dependent (a Miquel-type dependence),
and the cell has one dimension more than the naive count.
\end{remark}

\section{A Hall criterion for realizability}\label{sec:hall}

By Theorems~\ref{thm:indep} and~\ref{thm:deeper}, a CE-graph $H$ is
realizable if and only if $\Gamma_H$ has a positive fractional perfect
matching, that is, is regularizable (Definition~\ref{def:indep}).
Berge characterized regularizable graphs by a Hall-type condition on
independent sets~\cite{Berge1978} (see also~\cite{LovaszPlummer1986}).
We state his characterization in the form we need and include the
short proof, which allows loops and multiple edges. The tool is
Stiemke's theorem~\cite{Stiemke1915}: for a real matrix $M$, either
$Mz=0$ has a solution $z>0$, or there is $y$ with $y^TM\ge0$ and
$y^TM\ne0$.

\begin{theorem}[Berge]\label{thm:hall2}
Let $\Gamma$ be a connected graph. It has a positive fractional perfect
matching if and only if every nonempty independent set $I$ satisfies
$|\N(I)|\ge|I|$, and, when $|\N(I)|=|I|$, every edge with an end in
$\N(I)$ has an end in $I$; in that case $\Gamma$ is bipartite with
colour classes $I$ and $\N(I)$.
\end{theorem}
\begin{proof}
($\Rightarrow$) Let $x>0$ with $Ax=\mathbf 1$, and let $E_I$ be the set
of edges meeting $I$. Each of them has one end in $I$ and the other in
$\N(I)$, since $I$ is independent. Summing the equations over $I$ gives
$|I|=x(E_I)$, and over $\N(I)$ gives $|\N(I)|=x(E_I)+R$, where $R\ge0$
is the sum of $x$ over the ends at $\N(I)$ of edges not meeting $I$. So
$|\N(I)|\ge|I|$, and if equality holds then $R=0$, so, as $x>0$, every
edge at $\N(I)$ meets $I$. Then $I\cup\N(I)$ is closed under adjacency,
hence is all of $V(\Gamma)$, and every edge joins $I$ to $\N(I)$.

($\Leftarrow$) Suppose there is no positive solution. Stiemke's theorem
applied to $M=[A\,|\,-\mathbf1]$ gives $y\in\R^{V(\Gamma)}$ with
$y_u+y_v\ge0$ for every edge $uv$ (so $y_v\ge0$ at a loop), $\sum
y\le0$, and $(A^Ty,\sum y)\ne(0,0)$. For $s>0$ let $P_s=\{v:y_v\ge s\}$
and $I_s=\{v:y_v\le-s\}$. Then $I_s$ is independent and
$\N(I_s)\subseteq P_s$. Since
$y_v=\int_0^\infty(\mathbf 1[y_v\ge s]-\mathbf 1[y_v\le-s])\,ds$,
\[
0\ge\sum y=\int_0^\infty\bigl(|P_s|-|\N(I_s)|\bigr)ds+\int_0^\infty\bigl(|\N(I_s)|-|I_s|\bigr)ds\ge0 ,
\]
both integrands being nonnegative and piecewise constant. Hence
$\sum y=0$, and $P_s=\N(I_s)$ and $|\N(I_s)|=|I_s|$ for all but finitely
many $s>0$. If $y\ge0$, then $\sum y=0$ gives $y=0$, which is excluded.
Otherwise let $m=-\min y>0$. For $0<s<m$ the set $I_s$ is nonempty, so
for all but finitely many such $s$ the hypothesis makes $\Gamma$
bipartite with colour classes $I_s$ and $P_s$. The colour classes of a
connected bipartite graph are determined, and $I_s$ decreases with
$s$, so $I_s=X$ and $P_s=Y$ for all these $s$, where $X,Y$ are the
classes. Since $I_s=P_s=\emptyset$ for $s>m$, it follows that $y=-m$ on
$X$ and $y=m$ on $Y$. Every edge joins $X$ to $Y$, so $A^Ty=0$; and
$|X|=|Y|$ because $|\N(X)|=|X|$, so $\sum y=0$. This contradicts
$(A^Ty,\sum y)\ne(0,0)$.
\end{proof}

\begin{theorem}[strict Hall condition]\label{thm:hall}
Let $\Gamma$ be a connected graph that is not bipartite. It has a
positive fractional perfect matching if and only if $|\N(I)|>|I|$ for
every nonempty independent set $I$. In particular, a generic CE-graph
$G\in C_g$ is realizable if and only if $|\N(I)|>|I|$ for every
nonempty independent set $I$ of $\Gamma_G$, and then $|I|\le g$ for
every independent set.
\end{theorem}
\begin{proof}
If $\Gamma$ is not bipartite, the equality case of
Theorem~\ref{thm:hall2} cannot occur. For $G\in C_g$, $\Gamma_G$ is
connected and not bipartite (Section~\ref{sec:setting}), and
realizability is the existence of a positive fractional perfect
matching (Theorem~\ref{thm:indep}). Finally $|I|+|\N(I)|\le2g+2$ and
$|\N(I)|\ge|I|+1$ give $|I|\le g$.
\end{proof}

\begin{corollary}[dichotomy]\label{cor:dich}
Let $H$ be a CE-graph.
\begin{enumerate}
\item[(i)] If some vertex of $H$ has odd degree, then $\Gamma_H$ is not
bipartite, and $H$ is realizable if and only if $|\N(I)|>|I|$ for every
nonempty independent set $I$ of $\Gamma_H$. This includes every generic
graph.
\item[(ii)] If every vertex of $H$ has even degree, then the faces of
$H$ are two-colourable, the colour classes $X,Y$ being the colour
classes of $\Gamma_H$, and $H$ is realizable if and only if $|X|=|Y|$
and $|\N(A)|>|A|$ for every nonempty proper subset $A\subsetneq X$.
Equivalently, every edge of $\Gamma_H$ lies in a perfect matching of
$\Gamma_H$.
\end{enumerate}
\end{corollary}
\begin{proof}
A connected plane graph is bipartite if and only if all its faces have
even length, and the faces of $\Gamma_H$ are the cells of $T_H$, of
length $\deg v$ for the vertices $v$ of $H$. Part (i) is
Theorem~\ref{thm:hall} together with Theorem~\ref{thm:deeper}. In (ii),
if $x>0$ exists then $|X|=|Y|$, by summing the equations over each class;
and if $|\N(A)|=|A|$ for some proper $A\subsetneq X$, the equality
clause of Theorem~\ref{thm:hall2} would force $A\cup\N(A)=V(\Gamma_H)$,
so $A=X$. Conversely, a nonempty independent set has the form
$I=I_X\cup I_Y$ with no edges between $I_X\subseteq X$ and
$I_Y\subseteq Y$, so $\N(I)=\N(I_X)\sqcup\N(I_Y)$. The condition on $X$
implies the same for $Y$ (for $B\subsetneq Y$ apply it to
$X\setminus\N(B)$), and then $|\N(I)|=|I|$ forces $I\in\{X,Y\}$, for
which the equality clause holds. Finally, a positive fractional perfect
matching of a bipartite graph is a convex combination of perfect
matchings (Birkhoff--von Neumann, see~\cite{LovaszPlummer1986}), so
positivity means that every edge lies in a perfect matching; conversely
the average of perfect matchings covering all edges is positive.
\end{proof}

\begin{remark}
In case (ii) an independent set can have $g+1$ elements, so the bound
$|I|\le g$ fails at such levels. The octahedron graph of the remark
in Section~\ref{sec:deeper} has $\Gamma_H$ the cube graph, with
$|X|=|Y|=4$ and every edge in a perfect matching, so it is realizable,
in agreement with $\psi=\pi/3$; the strict condition of
Theorem~\ref{thm:hall} would reject it. In the generic case, two simple
consequences of Theorem~\ref{thm:hall} are that every face of a
realizable $G$ without a bridge touches at least two other faces, and
that the graph $G\in C_3$ dual to $K_4$ with a vertex stacked on each
face is not realizable.
\end{remark}

\section{Chord insertions}\label{sec:lift}

Inserting a chord into a face of a CE-graph, between interior points of
two of its sides, adds one face and two trivalent vertices, and does
not change the generation. Two successive chords therefore lead from a
graph with $2g$ faces to one with $2g+2$; this is the map
$C_{g-1}\to C_g$ of the title. This section works on the dual side,
where a chord is a vertex splitting, and characterizes when a
realizable graph stays realizable.

\subsection{Splittings}

Let $\Gamma$ be a connected graph and $w$ a vertex without loops, with
edges $e_1,\dots,e_s$ ($s\ge2$). Fix two of them, $e_i\ne e_j$, with far
ends $h_i,h_j$, and a partition $A_1\sqcup A_2$ of the remaining edges
at $w$. In the planar situation, $e_1,\dots,e_s$ are in cyclic order
and $A_1,A_2$ are the two open arcs of edges strictly between $e_i$ and
$e_j$; Section~\ref{sec:goodlift} uses arbitrary partitions.

\begin{definition}[splitting]\label{def:split}
The \emph{splitting} $\Phi(\Gamma)=\Phi_{w;i,j}(\Gamma)$ replaces $w$
by two vertices $w_1,w_2$. The edges of $A_1$ are reattached to $w_1$
and those of $A_2$ to $w_2$; each of $e_i,e_j$ is replaced by two
parallel edges with the same far end, one at $w_1$ and one at $w_2$;
and a new edge $\gamma=w_1w_2$ is added. Let $B_1$ (resp.\ $B_2$) be
the set of far ends of the edges in $A_1\cup\{e_i,e_j\}$ (resp.\
$A_2\cup\{e_i,e_j\}$), so that $h_i,h_j\in B_1\cap B_2$ and
$B_1\cup B_2=\N_\Gamma(w)$.
\end{definition}

Contracting $\gamma$ and merging the parallel pieces recovers $\Gamma$.
If $\Gamma=\Gamma_H$, and $w$ is a face of $H$ without a bridge on its
boundary, then $\Phi(\Gamma)=\Gamma_{H_1}$, where $H_1$ is $H$ with a
chord inserted in the face $w$ between interior points of the sides
$e_i$ and $e_j$; the chord is the edge $\gamma$, and the triangles
$w_1w_2h_i$ and $w_1w_2h_j$ of $T_{H_1}$ are the two new trivalent
vertices. In particular $\Phi(\Gamma)$ is not bipartite.

For a fractional perfect matching $x$ of $\Gamma$ write
$a_k=x(A_k)=\sum_{e\in A_k}x_e$ for $k=1,2$.

\begin{lemma}[lifting a matching]\label{lem:lift}
Let $x$ be a positive fractional perfect matching of $\Gamma$. There is
a positive fractional perfect matching $x'$ of $\Phi(\Gamma)$ with
$x'_\gamma=\tfrac12$, equal to $x$ on the edges away from $w$, and
whose two pieces of $e_i$ (resp.\ $e_j$) have sum $x_{e_i}$ (resp.\
$x_{e_j}$), if and only if $a_1<\tfrac12$ and $a_2<\tfrac12$.
Conversely, merging the pieces of a fractional perfect matching $x'$ of
$\Phi(\Gamma)$ gives a fractional perfect matching of $\Gamma$ if and
only if $x'_\gamma=\tfrac12$.
\end{lemma}
\begin{proof}
Let $p,q$ be the values of $x'$ on the pieces of $e_i,e_j$ at $w_1$, so
that the pieces at $w_2$ have $x_{e_i}-p$ and $x_{e_j}-q$. The equation
at $w_1$ is $a_1+p+q+\tfrac12=1$, and at $w_2$ it is
$a_2+(x_{e_i}-p)+(x_{e_j}-q)+\tfrac12=1$; the second follows from the
first and $a_1+a_2+x_{e_i}+x_{e_j}=1$. So the condition is $p+q=\tfrac12-a_1$
with $0<p<x_{e_i}$ and $0<q<x_{e_j}$, which is solvable if and only if
$0<\tfrac12-a_1<x_{e_i}+x_{e_j}=1-a_1-a_2$, that is,
$a_1<\tfrac12$ and $a_2<\tfrac12$. For the converse, adding the
equations at $w_1$ and $w_2$ shows that the merged values at $w$ sum to
$2-2x'_\gamma$, which is $1$ if and only if $x'_\gamma=\tfrac12$.
\end{proof}

\begin{remark}[geometric meaning]
For a planar splitting, a matching $x'$ with $x'_\gamma=\tfrac12$
corresponds to $\psi_\gamma=\pi/2$: the two circles adjacent across the
chord are orthogonal, and the chord subtends half of the cone angle at
each of $w_1,w_2$; the two remaining halves add up to $\pi$, the cone
angle at the merged vertex.
\end{remark}

\begin{proposition}[antipodal pair]\label{prop:anti}
Let $x$ be a positive fractional perfect matching of $\Gamma$, and let
$w$ be a vertex without loops and with $s\ge2$ edges in a cyclic order.
Then there are $e_i\ne e_j$ at $w$ whose two arcs have $a_1<\tfrac12$
and $a_2<\tfrac12$.
\end{proposition}
\begin{proof}
Lay the edges at $w$ as consecutive intervals of lengths $x_e$ on a
circle of length $1$. If some $x_e>\tfrac12$, take $e_i=e$ and any
other $e_j$: then $a_1+a_2<\tfrac12$. Otherwise choose a point $p$ in
the interior of an edge $e_i$ such that the antipodal point $p^*$, at
distance $\tfrac12$, lies in the interior of an edge $e_j$; then
$e_j\ne e_i$, since an interval of length at most $\tfrac12$ cannot
contain two points at distance $\tfrac12$ in its interior. Each of the
two arcs from $p$ to $p^*$ has length $\tfrac12$ and contains a
positive part of $e_i$ and of $e_j$, so $a_1,a_2<\tfrac12$.
\end{proof}

\subsection{Good and bad pairs}

Call the pair $(e_i,e_j)$, with its partition, \emph{good} if
$\Phi(\Gamma)$ has a positive fractional perfect matching, and
\emph{bad} otherwise. Since $\Phi(\Gamma)$ is not bipartite, by
Theorem~\ref{thm:hall} it is good if and only if $\Phi(\Gamma)$
satisfies the strict Hall condition. An independent set $J_0$ of
$\Gamma$ is \emph{tight} if $|\N(J_0)|=|J_0|+1$. For a tight $J_0$
with $w\in\N(J_0)$ let
\[
W(J_0)=\{\text{edges at }w\text{ whose far end is not in }\N(J_0)\};
\]
it contains the edges from $w$ to $J_0$, so it is nonempty.

\begin{theorem}[exact criterion]\label{thm:split}
Let $\Gamma$ be a connected graph with a positive fractional perfect
matching, and $w,e_i,e_j,A_1,A_2$ as above. The pair is bad if and only
if there is a tight independent set $J_0$ of $\Gamma$ with
$w\in\N(J_0)$ and $B_1\subseteq\N(J_0)$ or $B_2\subseteq\N(J_0)$;
equivalently, if and only if some such $W(J_0)$ is contained in $A_1$ or
in $A_2$.
\end{theorem}
\begin{proof}
Write $\N_1$ for neighbourhoods in $\Phi(\Gamma)$. Let $J$ be a
nonempty independent set of $\Phi(\Gamma)$; it cannot contain both
$w_1$ and $w_2$. We determine when $|\N_1(J)|>|J|$, using
Theorem~\ref{thm:hall2} for $\Gamma$.

\emph{$w_1,w_2\notin J$.} Then $J$ is independent in $\Gamma$, and
$|\N_1(J)|\ge|\N(J)|$, since $w$, if it lies in $\N(J)$, is replaced by
at least one of $w_1,w_2$. So $|\N_1(J)|>|J|$ unless $|\N(J)|=|J|$. In
that case $\Gamma$ is bipartite and $J$ is a colour class; as $w\notin
J$, $w\in\N(J)$ and all neighbours of $w$ lie in $J$, so both
$w_1,w_2\in\N_1(J)$ and $|\N_1(J)|=|J|+1$.

\emph{$J=J_0\cup\{w_1\}$.} Then $J_0$ is independent in $\Gamma$ and
$J_0\cap B_1=\emptyset$, and $\N_1(J)=N_0\cup B_1\cup\{w_2\}$ with
$N_0=\N(J_0)\setminus\{w\}$; so $|\N_1(J)|>|J|$ if and only if
$|N_0\cup B_1|\ge|J_0|+1$. This holds if $J_0=\emptyset$. If
$|\N(J_0)|=|J_0|$, then $\Gamma$ is bipartite with colour class $J_0$,
and $w\notin J_0$ because $J_0\cap B_1=\emptyset$ while $B_1\ne\emptyset$
consists of neighbours of $w$; so $w\in\N(J_0)$ and all neighbours of
$w$, in particular $B_1$, lie in $J_0$, a contradiction; this case does
not occur. If $|\N(J_0)|\ge|J_0|+2$, or $J_0$ is tight with
$w\notin\N(J_0)$, then $|N_0|\ge|J_0|+1$. Finally, if $J_0$ is tight
and $w\in\N(J_0)$, then $|N_0|=|J_0|$, and the requirement holds if and
only if $B_1\not\subseteq\N(J_0)$. The case $J=J_0\cup\{w_2\}$ is
symmetric, with $B_2$.

So the pair is bad exactly in the stated case. For the second
formulation, $B_1\subseteq\N(J_0)$ if and only if no edge of
$A_1\cup\{e_i,e_j\}$ lies in $W(J_0)$, that is, $W(J_0)\subseteq A_2$.
\end{proof}

\begin{theorem}[heaviness]\label{thm:bad}
Let $x$ be a positive fractional perfect matching of $\Gamma$ and $J_0$
a tight independent set with $w\in\N(J_0)$. Then $x(W(J_0))\ge\tfrac12$.
Consequently, if $a_1<\tfrac12$ and $a_2<\tfrac12$ for some positive
$x$, the pair is good.
\end{theorem}
\begin{proof}
As in the proof of Theorem~\ref{thm:hall2}, $|\N(J_0)|=|J_0|+R$, where
$R$ is the sum of $x$ over the ends at $\N(J_0)$ of edges not meeting
$J_0$; tightness gives $R=1$. The edges from $w$ to $\N(J_0)$ do not
meet $J_0$ and have both ends in $\N(J_0)$, so $R\ge2x(w\to\N(J_0))$,
where $x(w\to\N(J_0))$ is the sum of $x$ over these edges. Hence
$x(w\to\N(J_0))\le\tfrac12$ and
$x(W(J_0))=1-x(w\to\N(J_0))\ge\tfrac12$. If the pair were bad,
Theorem~\ref{thm:split} would give $W(J_0)\subseteq A_k$ for some tight
$J_0$ and some $k$, hence $a_k\ge\tfrac12$.
\end{proof}

\begin{remark}
Whether a pair is bad depends only on $\Gamma$, not on $x$. By
Theorem~\ref{thm:bad} and Proposition~\ref{prop:anti}, every loopless
vertex of a regularizable $\Gamma$ has a good pair. A pair is blocked
only by a set $W(J_0)$ of mass at least $\tfrac12$ lying inside one arc.
\end{remark}

\begin{theorem}[even degrees: no bad pair]\label{thm:even}
If $\Gamma$ is bipartite and has a positive fractional perfect
matching, then every pair at every loopless vertex $w$ is good.
\end{theorem}
\begin{proof}
Let $X,Y$ be the colour classes, and let $J_0=J_X\cup J_Y$ be a tight
independent set, with $J_X\subseteq X$, $J_Y\subseteq Y$. There are no
edges between $J_X$ and $J_Y$, so $\N(J_0)=\N(J_X)\sqcup\N(J_Y)$. By
Theorem~\ref{thm:hall2}, $|\N(J_X)|\ge|J_X|$ with equality only if
$J_X\in\{\emptyset,X\}$, and likewise for $J_Y$. Tightness means the
total excess is $1$, so one of $J_X,J_Y$ has excess $1$ and the other
excess $0$. If, say, $J_X=X$, then $\N(J_X)=Y$ forces $J_Y=\emptyset$,
and the total excess would be $0$. Hence $J_0$ lies in one colour class.
If $w\in Y$ and $w\in\N(J_0)$, then $J_0\subseteq X$, so
$\N(J_0)\subseteq Y$, whereas $\emptyset\ne B_1,B_2\subseteq X$. So
$B_k\subseteq\N(J_0)$ is impossible, and by Theorem~\ref{thm:split} no
pair is bad. The case $w\in X$ is symmetric.
\end{proof}

\subsection{Good pairs are exactly the liftable ones}\label{sec:goodlift}

By Lemma~\ref{lem:lift} and Theorem~\ref{thm:bad}, a pair with
$a_1,a_2<\tfrac12$ for some positive $x$ is good. We now prove the
converse, which needs neither planarity nor a cyclic order at $w$. The
tool is a weighted form of Theorem~\ref{thm:hall2}, for arbitrary
positive demands.

\begin{theorem}[demand-weighted Hall]\label{thm:demand}
Let $\Psi$ be a graph with incidence matrix $A$ (a loop counting twice)
and $b:V(\Psi)\to\R_{>0}$. There is $x>0$ on the edges with $Ax=b$ if
and only if every nonempty independent set $I$ satisfies
\[
b(\N(I))\ge b(I),\quad\text{and if equality holds, every edge with an end in }\N(I)\text{ has an end in }I. \tag{H}
\]
\end{theorem}
\begin{proof}
($\Rightarrow$) As in Theorem~\ref{thm:hall2}: $b(I)=x(E_I)$ and
$b(\N(I))=x(E_I)+R$ with $R\ge0$, and equality forces $R=0$.

($\Leftarrow$) Suppose there is no positive solution. Stiemke's theorem
applied to $[A\,|\,-b]$ gives $y$ with $y_u+y_v\ge0$ on every edge (so
$y_v\ge0$ at loops), $b\cdot y\le0$, and $(A^Ty,\,b\cdot y)\ne(0,0)$.
With $P_s,I_s$ as before, $I_s$ is independent, $\N(I_s)\subseteq P_s$,
and since $b>0$,
\[
0\ge b\cdot y=\int_0^\infty\bigl(b(P_s)-b(\N(I_s))\bigr)ds+\int_0^\infty\bigl(b(\N(I_s))-b(I_s)\bigr)ds\ge0,
\]
both integrands being nonnegative (the second by (H)) and piecewise
constant. Hence $b\cdot y=0$, and for all but finitely many $s>0$,
$P_s=\N(I_s)$ and $b(\N(I_s))=b(I_s)$. If $y\ge0$, then $b\cdot y=0$
gives $y=0$, which is excluded. Otherwise let $m=-\min y>0$. For $s>m$,
$I_s=\emptyset$, hence $P_s=\emptyset$, so $y\le m$. For all but
finitely many $s\in(0,m)$, $I_s$ is nonempty with
$b(\N(I_s))=b(I_s)$, so by (H) every edge with an end in $\N(I_s)=P_s$
has an end in $I_s$. Let $uv$ be an edge with $y_u\ge y_v$. If
$y_u\le0$ then $y_u=y_v=0$. If $y_u>0$, then for all but finitely many
$s<y_u$ the vertex $u\in P_s$ is not in $I_s$, so $v\in I_s$, that is,
$y_v\le-s$; letting $s\to y_u$ gives $y_u+y_v\le0$, hence $=0$ (a loop
at such a $u$ is impossible). So $A^Ty=0$, which together with
$b\cdot y=0$ is a contradiction.
\end{proof}

For $b\equiv\mathbf 1$ this is Theorem~\ref{thm:hall2}.

\begin{theorem}[good $\Leftrightarrow$ liftable]\label{thm:goodlift}
Let $\Gamma$ be a connected graph with a positive fractional perfect
matching, and $w,e_i,e_j,A_1,A_2$ as in Definition~\ref{def:split},
with an arbitrary partition. The following are equivalent:
\begin{enumerate}
\item[(i)] the pair is good: $\Phi(\Gamma)$ has a positive fractional
perfect matching;
\item[(ii)] $\Gamma$ has a positive fractional perfect matching $x$ with
$x(A_1)<\tfrac12$ and $x(A_2)<\tfrac12$.
\end{enumerate}
\end{theorem}
\begin{proof}
(ii)$\Rightarrow$(i) is Lemma~\ref{lem:lift}. For (i)$\Rightarrow$(ii),
let $\Psi=\Phi(\Gamma)-\gamma$, with demands $b(w_1)=b(w_2)=\tfrac12$
and $b=1$ elsewhere. A positive solution of $Ax=b$ on $\Psi$ is a
positive fractional perfect matching of $\Phi(\Gamma)$ with
$x'_\gamma=\tfrac12$, and merging the pieces of $e_i$ and $e_j$ gives,
by Lemma~\ref{lem:lift}, a positive matching of $\Gamma$ with
$a_1,a_2<\tfrac12$. So it suffices to verify (H) for $\Psi$. By (i) and
Theorem~\ref{thm:hall}, $|\N_\Phi(J)|>|J|$ for every nonempty
independent set $J$ of $\Phi(\Gamma)$, and $\Gamma$ satisfies (H) with
$b\equiv1$ (Theorem~\ref{thm:hall2}). Let $I$ be a nonempty independent
set of $\Psi$.

\emph{(a) $w_1,w_2\notin I$.} Then $I$ is independent in $\Gamma$ and in
$\Phi(\Gamma)$, and $\N_\Psi(I)=\N_\Phi(I)$, so $|\N_\Psi(I)|\ge|I|+1$.
Thus $b(\N_\Psi(I))=|\N_\Psi(I)|-\tfrac12\#\{k:w_k\in\N_\Psi(I)\}\ge|I|$,
with equality only if $|\N_\Psi(I)|=|I|+1$ and $w_1,w_2\in\N_\Psi(I)$.
In that case $w\in\N_\Gamma(I)$ and $|\N_\Gamma(I)|=|I|$, so by (H) for
$\Gamma$ every edge of $\Gamma$ at $\N_\Gamma(I)$ meets $I$. The edges
of $\Psi$ at $\N_\Psi(I)$ come from such edges (those at $w_1,w_2$ from
edges at $w$, whose far ends then lie in $I$), so the equality clause
holds.

\emph{(b) $w_1\in I$, $w_2\notin I$.} Write $I=J_0\cup\{w_1\}$; then
$J_0$ is independent in $\Gamma$, $J_0\cap B_1=\emptyset$ and
$b(I)=|J_0|+\tfrac12$. With $N_0=\N_\Gamma(J_0)\setminus\{w\}$, the set
$I$ is independent in $\Phi(\Gamma)$ with
$\N_\Phi(I)=N_0\cup B_1\cup\{w_2\}$, so $|N_0\cup B_1|\ge|J_0|+1$. Since
$b(\N_\Psi(I))\ge|N_0\cup B_1|$, we get $b(\N_\Psi(I))\ge|J_0|+1>b(I)$.
The case $w_2\in I$, $w_1\notin I$ is symmetric.

\emph{(c) $w_1,w_2\in I$.} Write $I=J_0\cup\{w_1,w_2\}$; then
$J_0\cap\N_\Gamma(w)=\emptyset$, so $J_0\cup\{w\}$ is independent in
$\Gamma$, $b(I)=|J_0|+1$ and $\N_\Psi(I)=\N_\Gamma(J_0\cup\{w\})$. By
(H) for $\Gamma$, $b(\N_\Psi(I))\ge|J_0|+1$, and in case of equality
every edge of $\Gamma$ at $\N_\Gamma(J_0\cup\{w\})$ meets
$J_0\cup\{w\}$; the corresponding edges of $\Psi$ meet $I$.

So (H) holds for $\Psi$, and Theorem~\ref{thm:demand} gives the
positive solution.
\end{proof}

\begin{corollary}\label{cor:goodlift}
Under the hypotheses of Theorem~\ref{thm:goodlift}, the hyperplane
$x'_\gamma=\tfrac12$ meets the set of positive fractional perfect
matchings of $\Phi(\Gamma)$ if and only if that set is nonempty. In
particular, in the planar setting, a chord can be inserted with
$\psi_\gamma=\pi/2$ exactly for the good pairs, which
Theorem~\ref{thm:split} characterizes.
\end{corollary}

\subsection{The immersion}

\begin{corollary}[the immersion $C_{g-1}\to C_g$]\label{cor:imm}
Let $H=G/Z$, with $G\in C_{g-1}$ and $Z$ as in
Definition~\ref{def:contraction}, be realizable, and suppose that $H$
has a face without a bridge on its boundary. Then two successive chord insertions,
at good pairs, give a realizable graph $H'=G'/Z$ with $G'\in C_g$, of
the same generation as $H$, together with a lift of every solution
along the first chord. If all vertices of $H$ have even degree, every
pair is good at the first step. In every case $H'$ has a vertex of
degree $3$, so $\Gamma_{H'}$ is not bipartite.
\end{corollary}
\begin{proof}
By Proposition~\ref{prop:anti} and Theorem~\ref{thm:bad}, a good pair
exists at every loopless vertex of $\Gamma_H$, and Lemma~\ref{lem:lift}
lifts every positive matching $x$ with $a_1,a_2<\tfrac12$. The graph
$H_1$ after one chord has $2g+1$ faces; the two faces into which the
chord cuts the bridge-free face have no bridge on their boundary, and the
system of $H_1$ is again $A_{H_1}x=\mathbf 1$, $x>0$, so the same
argument applies to it, giving
$H'$ with $2g+2$ faces and a positive matching. The chords are disjoint
from $Z$, so $H'=G'/Z$, where $G'$ is $G$ with the two chords inserted;
$G'$ is trivalent, connected and without loops, so $G'\in C_g$, and $H'$
is realizable by Theorem~\ref{thm:deeper}. If $\Gamma_H$ is bipartite,
every pair is good by Theorem~\ref{thm:even}. The ends of the chords are
vertices of degree $3$.
\end{proof}

\section{Expansions, lifting, and parity}\label{sec:expand}

\subsection*{The dictionary: ones for $\theta$, zeros for $\psi$}
Let $H=G/Z$ be as in Definition~\ref{def:contraction}. In the thesis's normalised variables $\theta_e=\theta^*_e/\pi=1-\psi_e/\pi\in(0,1)$ the vertex equations read $\sum_{e\in\partial f}\theta_e=\mathrm{val}(f)-1$ for each face $f$, where $\mathrm{val}(f)$ is the number of sides of $f$. Extend a solution $\theta'$ of $H$ by $\theta_e=1$ for $e\in Z$ (equivalently $\psi_e=0$). If $z_f$ edges of $Z$ lie on $\partial f$, then
\[
\sum_{e\in\partial f}\theta_e=\sum_{e\notin Z}\theta'_e+z_f=\bigl(\mathrm{val}_H(f)-1\bigr)+z_f=\mathrm{val}_G(f)-1 ,
\]
so the extension solves the equations of $G$. Extending by $0$ would give $\mathrm{val}_G(f)-1-z_f$, which is wrong whenever $z_f>0$. The extension lies on the boundary of the open cube ($\theta=1$ on $Z$). By Lemma~\ref{lem:contr}, in $\theta$-form,
\[
\sum_{e\in E_H(S')}\theta_e-|S'|=\sum_{e\in E_G(S)}\theta_e-|S| ,
\]
so a face inequality of $H$ is literally the corresponding face inequality of $G$ evaluated at this boundary point. Below we regard $\overline P(H)$ as a set of vectors $\theta$ through $\theta=1-\psi/\pi$, and write $D_H(S')(\theta)$ for the value of $D_H(S')$ at the corresponding $\psi$.

\subsection*{The argument by contradiction, and what it needs}
\begin{proposition}\label{prop:contra}
Let $\theta'$ satisfy the vertex equations of $H$ with $0<\theta'<1$, suppose it violates a face inequality, $D_H(S')(\theta')\le0$, and let $\theta=(\theta',\mathbf 1_Z)\in\overline{P}(G)$. Then $D_G(S)(\theta)=D_H(S')(\theta')\le0$. If $P^\circ(G)\neq\emptyset$ and $G$ is face independent (in the open sense), then $D_G(S)\ge0$ on $\overline P(G)$ by continuity, hence $D_H(S')(\theta')=0$; and by affineness, either $D_H(S')>0$ at every such $\theta'$ or $D_H(S')\equiv0$ on all of them.
\end{proposition}
\begin{proof}
The first claim is Lemma~\ref{lem:contr}. If $D_G(S)(\theta)<0$, points of $P^\circ(G)$ near $\theta$ would violate the face inequality. For the last claim, the vectors $\theta'$ in question form the relative interior of the face $\{\theta_Z=1\}$ of $\overline P(G)$, on which the affine function $D_G(S)\ge0$; an affine function that is nonnegative on a convex set and vanishes at a relative interior point vanishes identically.
\end{proof}

So the argument by contradiction shows that open-form independence of $G$ makes the face inequalities of $H$ hold weakly, and strictly unless there is an implicit equality. Excluding implicit equalities needs one of two things. (a) The closed form $D_G(S)>0$ on $\overline P(G)$, which is Theorem~\ref{thm:indep}; then Theorem~\ref{thm:deeper} follows with no lifting. (b) The thesis's route~\cite[Lemma~6.10 and Prop.~6.6]{Thesis}: lift $\theta'$ to an \emph{interior} solution of a one-step expansion $H_e$ by giving the new edge $\theta_e=1-\varepsilon$ and alternating $\pm\varepsilon$ along an even circuit of the dual through $e$, chosen so that the face sums change by $0$ or by some $\delta\in(0,1)$; the extra cell cancels the new edge to first order, so $D_{H_e}(S^e)\le D_H(S')$ at the lift, and independence of $H_e$ gives $D_H(S')>0$. Route (b) needs $H_e$ to be realizable, which is the question answered next.

\subsection*{When is a one-step expansion realizable?}
A one-step expansion of $H$ splits a vertex $v$ of degree $d\ge4$ into two vertices joined by a new edge. In $\Gamma=\Gamma_H$ this adds a diagonal $e=f_af_b$ between non-consecutive corners $f_a,f_b$ of the cell of $v$, cutting it into cells with $b-a+1$ and $d-(b-a)+1$ sides; the new vertices have these degrees.

\begin{theorem}[one-step expansion]\label{thm:expand}
Let $H$ be a realizable CE-graph and $H_e$ a one-step expansion of it, as above. If some vertex of $H$ has odd degree ($\Gamma$ not bipartite) then $H_e$ is realizable. If all degrees of $H$ are even ($\Gamma$ bipartite with classes $X,Y$) then $H_e$ is realizable if and only if $f_a,f_b$ have different colours, equivalently iff $b-a$ is odd, equivalently iff both new vertices have even degree. (A diagonal with $f_a=f_b$ counts as same colour.)
\end{theorem}
\begin{proof}
Independent sets of $\Gamma+e$ are independent sets of $\Gamma$, and $\N_{\Gamma+e}(I)\supseteq\N_\Gamma(I)$.

\emph{$\Gamma$ not bipartite.} Theorem~\ref{thm:hall} gives $|\N_\Gamma(I)|>|I|$ for every nonempty independent $I$, hence the same in $\Gamma+e$, which is connected and not bipartite; so $H_e$ is realizable.

\emph{$\Gamma$ bipartite, $f_a\in X$, $f_b\in Y$.} Then $\Gamma+e$ is bipartite with the same classes, $|X|=|Y|$, and $|\N_{\Gamma+e}(A)|\ge|\N_\Gamma(A)|>|A|$ for proper nonempty $A\subsetneq X$; Corollary~\ref{cor:dich}(ii) applies.

\emph{$\Gamma$ bipartite, $f_a,f_b$ of the same colour, say in $X$ (or $f_a=f_b$).} Then $\Gamma+e$ is not bipartite, $Y$ is independent in it, and $\N(Y)=X$ because $\Gamma$ is connected; so $|\N(Y)|=|Y|$, which violates strict Hall.
\end{proof}

\begin{corollary}[several diagonals]\label{cor:multi}
Let $\Gamma$ be bipartite and realizable, and add diagonals of the cells, each of type $XX$, $YY$ or $XY$ according to the colours of its ends. The result is realizable iff there is no $XX$ and no $YY$ diagonal, or there is at least one of each.
\end{corollary}
\begin{proof}
With neither, the graph stays bipartite and Corollary~\ref{cor:dich}(ii) applies. With only $XX$ (resp.\ only $YY$) diagonals, $Y$ (resp.\ $X$) is independent with $|\N|=|\text{class}|$. With both, no independent set contains a whole colour class, so every independent $I=I_X\cup I_Y$ has $I_X\subsetneq X$, $I_Y\subsetneq Y$, and $|\N_{\Gamma}(I)|=|\N(I_X)|+|\N(I_Y)|\ge|I|+1$ if $I\ne\emptyset$ by strict Hall on proper subsets; the graph is not bipartite, so Theorem~\ref{thm:hall} applies.
\end{proof}

\begin{corollary}[which graphs cannot be lifted one generation]\label{cor:exc}
A realizable non-generic CE-graph $H$ has a realizable one-step expansion if and only if some vertex has odd degree, or all degrees are even and some vertex has degree at least $6$. Hence the realizable graphs with no realizable one-step expansion are exactly the realizable \emph{4-regular} graphs (all degrees $4$; with $2g+2$ faces they have $2g$ vertices). Each of them has a realizable two-step expansion: split one vertex so that the diagonal is of type $XX$ and another so that it is of type $YY$ (each degree-4 cell offers one diagonal of each type).
\end{corollary}
\begin{proof}
A cell with $2m\ge6$ sides has diagonals with $b-a=3$ (odd, both new degrees $\ge4$); a $4$-cell has only $b-a=2$, whose two diagonals join the two $X$-corners or the two $Y$-corners. Apply Theorem~\ref{thm:expand} and Corollary~\ref{cor:multi}.
\end{proof}

\begin{proposition}[realizable resolutions]\label{prop:resol}
Let $H$ be a realizable CE-graph such that every cell of $T_H$ has distinct vertices. Then $H=G/Z$ for a realizable generic graph $G$ and a forest $Z$. If some vertex of $H$ has odd degree, every triangulation of the cells of $\Gamma_H$ gives such a $G$; if all degrees are even, a triangulation gives a realizable $G$ iff it contains a diagonal of type $XX$ and one of type $YY$ (or only $XY$ diagonals, which is impossible for a triangulation).
\end{proposition}
\begin{proof}
Triangulating every cell of size $\ge4$ expands each vertex of degree $\ge4$ into a trivalent tree, so $G$ is generic and $G/Z=H$. If $\Gamma_H$ is not bipartite, adding diagonals keeps it non-bipartite and only enlarges neighbourhoods, so the strict Hall condition is preserved (as in the proof of Theorem~\ref{thm:expand}). If $\Gamma_H$ is bipartite, all cells have even size $\ge4$, and there are at least two cells (one cell would mean one vertex, hence monogons). Fan-triangulate one cell from an $X$-corner (this contains an $XX$ diagonal) and another from a $Y$-corner (a $YY$ diagonal), and triangulate the rest arbitrarily; Corollary~\ref{cor:multi} gives realizability. A triangulation cannot use only $XY$ diagonals, because its triangles are odd cycles.
\end{proof}

\begin{figure}[htbp]
\centering
\begin{tikzpicture}[scale=1.5,v/.style={circle,draw,thick,fill=white,inner sep=1.5pt}]
\coordinate (a) at (-1.6,-0.8); \coordinate (b) at (1.6,-0.8);
\coordinate (c) at (0,1.5); \coordinate (d) at (0,0);
\draw[thick] (a) -- (b);
\draw[thick] (a) to[bend right=35] (b);
\draw[thick] (a) to[bend left=30] (c);
\draw[thick] (b) to[bend right=30] (c);
\draw[thick] (c) to[bend left=28] (d);
\draw[thick] (c) to[bend right=28] (d);
\draw[thick] (a) -- (d) (b) -- (d);
\foreach \p/\l in {a/1,b/2,c/3,d/4} \node[v] at (\p) {\scriptsize \l};
\end{tikzpicture}
\caption{The second realizable $4$-regular graph of genus $2$: $K_4$
with the perfect matching $\{12,34\}$ doubled. Its faces are two
two-sided faces and four triangles (the outer face is the triangle
bounded by the lower edge $12$ and the edges $13$, $23$).}
\label{fig:k4double}
\end{figure}
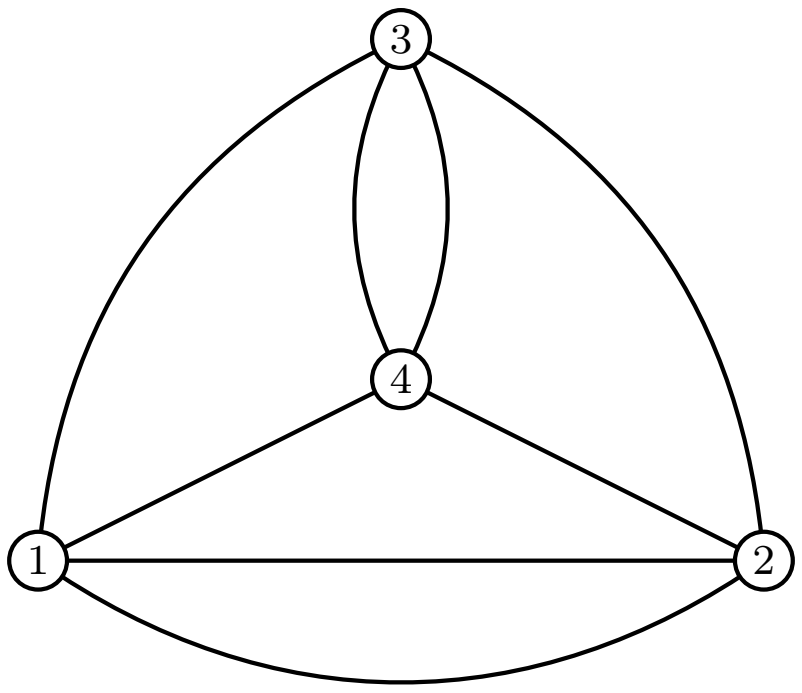

\begin{remark}[relation to the thesis]
In Chapter 6 the thesis proves that every realizable non-generic graph other than CE(160) arises by contraction from a realizable one, using an ``even circuit'' criterion (an even circuit through the new edge $e$ in the dual of the expanded graph), an ``odd circuit'' criterion and ``valence'' criteria, checked by inspection of its list of 165 graphs. For bipartite $\Gamma$, every cycle through $e$ in $\Gamma+e$ has length $b-a+1$ plus an even number, so an even circuit through $e$ exists iff $f_a,f_b$ have different colours: the even circuit criterion is the bipartite case of Theorem~\ref{thm:expand}. The exceptional graph CE(160), which has four vertices of degree $4$ and can be lifted only two generations, is the $4$-regular case of Corollary~\ref{cor:exc}. The corollary predicts that the exceptions are \emph{all} realizable 4-regular graphs. In genus 2 there are exactly two of them (exhaustive enumeration of Section~\ref{sec:verify}), with vertex-multiplicity profiles $(0,1,3)^4$ (two triple-edge pairs joined by single edges, as drawn for $CE(160)$) and $(1,1,2)^4$ ($K_4$ with a doubled perfect matching); both are faces of realizable generic cells, and none of their one-step expansions is realizable, as the corollary predicts. The first is $CE(160)$. The second does not appear in the thesis's list of $165$ graphs. It has generation $4$ (it is obtained from a trivalent graph by four contractions), and it is realizable: $\psi=\pi/2$ on each of the four doubled edges and $\psi=\pi/4$ on the four single edges solve $L^\circ$, since each two-sided face receives $\pi/2+\pi/2$ and each triangle $\pi/2+\pi/4+\pi/4$ (Figure~\ref{fig:k4double}). Since it has no realizable one-step expansion, it is, like $CE(160)$, an exception to the lifting step~\cite[Lemma~6.10]{Thesis} on which the thesis's proof of face-constraint independence for all genus-two graphs~\cite[Prop.~6.6]{Thesis} rests; Theorem~\ref{thm:deeper} covers it with no lifting.
\end{remark}

\section{Continuity of the realization homeomorphism}\label{sec:continuity}

Let $\mathrm{Teich}(0,2g+2)$ be the Teichmüller space of hyperbolic spheres with $2g+2$ labelled cone points of angle $\pi$, a real-analytic manifold of dimension $4g-2$; through the branched double cover it is also the Teichmüller space of the hyperelliptic locus. Fix a CE-graph $H$ with $2g+2$ faces and $T=T_H$, and let $\mathrm{Real}(T)\subseteq\mathrm{Teich}(0,2g+2)$ be the set of marked cone spheres whose Delaunay decomposition is $T$, the marking identifying the cone points with the vertices of $T$ and the decomposition with $T$. Theorem~\ref{thm:realization} gives a bijection $\rho:P^\circ(H)\to\mathrm{Real}(T)$, which we now show is a homeomorphism, $P^\circ(H)$ having its Euclidean topology and $\mathrm{Real}(T)$ the topology induced from $\mathrm{Teich}(0,2g+2)$. In this section we use the coordinates $\theta^*=\pi-\psi$ on $P^\circ(H)$. Two citations are used, in the same spirit as Theorem~\ref{thm:sp}: one for the regularity of the forward map, one for real-analyticity of the Weierstrass points on Teichmüller space; both are standard and are not reproved here. The backward direction is proved in full; we give the details because they are elementary.

\subsection*{Forward direction: $\theta^*\mapsto$ surface}
Springborn's construction proceeds through Bobenko and Springborn's variational principle: for fixed $\theta^*$, the radii $(r_f)$ for which the angle around every centre $c_f$ is $2\pi$ are the critical point of a smooth, strictly convex function $E(\cdot\,;\theta^*)$ on the space of admissible log-radii, the function depending smoothly (real-analytically) on $\theta^*$ and its gradient being exactly the vector of angle defects.

\begin{fact}[Bobenko--Springborn, cited]\label{fact:convex}
$E(\cdot\,;\theta^*)$ is real-analytic in $(\text{log-radii},\theta^*)$ jointly, and strictly convex in the log-radii for each fixed $\theta^*\in(0,\pi)^E$, with Hessian positive definite on the subspace transverse to the (trivial, since the surface has no continuous isometries once $2g+2\ge5$) group of global moves.
\end{fact}

Given this, the radii $(r_f)(\theta^*)$ are, by the implicit function theorem applied at the unique critical point (invertible Hessian), a real-analytic function of $\theta^*$ on $P^\circ(H)$. The developing map assembling the kites from $(r_f,\theta^*)$ is then an explicit composition of hyperbolic trigonometric formulas (the construction of Definition~\ref{def:pattern}), hence real-analytic in $(r_f,\theta^*)$; and the induced point of $\mathrm{Teich}(0,2g+2)$ (via, e.g., the traces of the holonomy representation on a fixed generating set, or the positions of a fixed set of marked points) depends continuously on the developing map's local data. So $\rho$ is continuous, indeed real-analytic.

\subsection*{Backward direction: surface $\mapsto\theta^*$}
Write $X\in\mathrm{Real}(T)$; let $v$ be a vertex of $T$ (a cone point) and $f$ a face of $T$ at $v$ (a circumcircle centre); both are honest points of $X$, hence of the universal cover, once a lift is fixed.

\begin{lemma}[explicit formula]\label{lem:explicit}
Let $e=(v,v')$ be a $T$-edge with the two triangles at it having circumcentres $c_f,c_{f'}$ and circumradii $r_f,r_{f'}$ (all determined from the three vertex positions of each triangle by the hyperboloid-model formulas below). Then
\[
\theta^*_e=\arccos\!\left(\frac{\cosh d(c_f,c_{f'})-\cosh r_f\cosh r_{f'}}{\sinh r_f\sinh r_{f'}}\right).
\]
In the hyperboloid model ($\langle x,x\rangle=-x_0^2+x_1^2+x_2^2$, $x_0>0$, $\langle\cdot,\cdot\rangle$ the Minkowski form): for a triangle with vertices $p_1,p_2,p_3$, the circumcentre is the unique unit timelike vector $c$ (up to sign, fixed by $c_0>0$) with $\langle c,p_1-p_2\rangle=\langle c,p_2-p_3\rangle=0$, and $r=\mathrm{arccosh}(-\langle c,p_1\rangle)$; and $d(c_f,c_{f'})=\mathrm{arccosh}(-\langle c_f,c_{f'}\rangle)$.
\end{lemma}
\begin{proof}
$c$ is characterised by equidistance from $p_1,p_2,p_3$, i.e.\ $\langle c,p_i\rangle$ equal for $i=1,2,3$ and $\langle c,c\rangle=-1$. The two equations $\langle c,p_1-p_2\rangle=\langle c,p_2-p_3\rangle=0$ cut out a line in the $3$-dimensional ambient space; for the triangles of a Delaunay decomposition the circumcircle exists, so this line is timelike and meets the hyperboloid in two points $\pm c$, one with $c_0>0$. The formula for $\theta^*_e$ is the hyperbolic law of cosines in the triangle $(v,c_f,c_{f'})$, which has sides $r_f,r_{f'}$ at $v$ and angle $\psi_e=\pi-\theta^*_e$ there: $\cosh d(c_f,c_{f'})=\cosh r_f\cosh r_{f'}-\sinh r_f\sinh r_{f'}\cos\psi_e$.
\end{proof}

Each ingredient of Lemma~\ref{lem:explicit} (solving a $2\times3$ linear system, normalising to the hyperboloid, $\mathrm{arccosh}$, the final $\arccos$) is real-analytic on the open set where the linear system has rank $2$ (the three points not lying on a common geodesic) and the argument of $\mathrm{arccosh}$ resp.\ $\arccos$ stays $>1$ resp.\ in $(-1,1)$. So $\theta^*_e$ is a real-analytic function of the four relevant vertex positions $(v,v',w,w')$ (the two triangles' vertices) on that open set, and it is finite and lies in $(0,\pi)$ exactly when $X$ genuinely realizes those two triangles as adjacent Delaunay cells with a non-degenerate (non-cocircular-with-a-fifth-point) edge.

\begin{fact}[real-analyticity of marked points, cited]\label{fact:analytic}
The map from $\mathrm{Teich}(0,2g+2)$ (or the hyperelliptic locus of $\mathrm{Teich}(g)$, via the branched cover) to the positions of its $2g+2$ marked points, in any fixed local frame (e.g.\ three of them sent to fixed points by an auxiliary normalisation, or via the developing map of a fixed base surface), is real-analytic; this is the standard analytic dependence of a hyperbolic structure, and its marked points, on its Teichmüller parameters.
\end{fact}

\begin{proposition}[continuity of $\rho^{-1}$; triangulated cells are open]\label{prop:open}
For every $T$, the map $\rho^{-1}:\mathrm{Real}(T)\to P^\circ(H)$, $X\mapsto(\theta^*_e(X))_e$, is real-analytic on $\mathrm{Real}(T)$ with the topology induced from $\mathrm{Teich}(0,2g+2)$. If $T$ is a triangulation, $\mathrm{Real}(T)$ is open in $\mathrm{Teich}(0,2g+2)$.
\end{proposition}
\begin{proof}
By Lemma~\ref{lem:explicit} each $\theta^*_e$ is the composition of the real-analytic marked-point map of Fact~\ref{fact:analytic} with the explicit real-analytic formula above, evaluated at the vertices of the two cells bordering $e$ (for a cell with more than three vertices, at any three of them). The domain of the formula is open (non-collinearity, timelike circumcentre and the ranges of $\mathrm{arccosh}$ and $\arccos$ are strict conditions), so $\theta^*_e$ is real-analytic near every $X_0\in\mathrm{Real}(T)$.

Now let $T$ be a triangulation and $X_0\in\mathrm{Real}(T)$. For $X$ near $X_0$ the geodesic triangles with the combinatorics of $T$ persist, their circumcentres exist, and by continuity $\psi_e(X)=\pi-\theta^*_e(X)\in(0,\pi)$ for every edge. Around each cone point the wedges between the radii to consecutive circumcentres have the angles $\psi_e(X)>0$, and their sum is the total turning around the cone point, which is constant, hence equal to the cone angle $\pi$. So the circumcircles form a hyperbolic circle pattern of type $T$ on the cone sphere of $X$, with intersection angles $\theta^*(X)\in(0,\pi)$ and centres at regular points. The argument for (b)$\Rightarrow$(a) in Theorem~\ref{thm:realization} (Lemma~\ref{lem:convex} and the Voronoi comparison) uses only such a pattern, and shows that $T$ is the Delaunay decomposition of $X$. Hence a neighbourhood of $X_0$ lies in $\mathrm{Real}(T)$.
\end{proof}

\begin{theorem}\label{thm:homeo}
$\rho:P^\circ(H)\to\mathrm{Real}(T)$ is a homeomorphism. If $T$ is a triangulation, it is a real-analytic diffeomorphism of the $(4g-2)$-dimensional polytope $P^\circ(H)$ onto an open subset of $\mathrm{Teich}(0,2g+2)$.
\end{theorem}
\begin{proof}
Bijective by Theorem~\ref{thm:realization}; continuous (real-analytic) in both directions by the forward-direction discussion and Proposition~\ref{prop:open}; for a triangulation, $\dim P^\circ(H)=4g-2$ by Theorem~\ref{thm:realization}.
\end{proof}

\section{Computational verification of the cell decomposition}\label{sec:verify}

For a cell decomposition $T=T_H$ we write $P^\circ(T)=P^\circ(H)$.
Theorems~\ref{thm:realization} and~\ref{thm:homeo}, together with
Lemma~\ref{lem:face}, describe a decomposition of $\mathrm{Teich}(0,2g+2)$
into the sets $\mathrm{Real}(T)\cong P^\circ(T)$, one for each realizable
Delaunay decomposition $T$ of the cone sphere $O=X/\tau$, invariant under the mapping class group,
with no marked points beyond the Weierstrass points themselves. Each cell
is a relatively open convex polytope, hence a ball, and its codimension-one
faces inside $\mathrm{Teich}(0,2g+2)$ are again cells of the decomposition.
This section tests the global consistency of the decomposition. It checks
that the cells, taken all together, give the right orbifold Euler
characteristic and the right rational cohomology of
$\HH_g=\MM_{0,2g+2}/S_{2g+2}$. Both invariants are known independently,
so the test can fail. It does not fail, in genus $2$ or genus $3$.

\subsection*{What is computed}

Put $n=2g+2$. A \emph{cell} is a connected combinatorial map $T$ on $S^2$
with $n$ vertices, every face of degree at least $3$, and a solution
$x>0$ of the vertex equations $Ax=\mathbf 1$ (the normalisation
$x=\psi/\pi$ of Section~\ref{sec:setting}). By Theorems~\ref{thm:deeper}
and~\ref{thm:realization} this is exactly realizability, and it forces every
vertex of $T$ to have degree at least $2$ (no monogon in $H=T^*$). By
Theorem~\ref{thm:realization} and Lemma~\ref{lem:rank},
\[
\dim P^\circ(T)=|E(T)|-\rank A,\qquad \rank A=\begin{cases}n,&T\text{ not bipartite},\\ n-1,&T\text{ bipartite},\end{cases}
\]
so the bipartite (even-degree) cells carry the extra Miquel-type
dimension. The stabiliser of the cell $P^\circ(T)$ in
$\mathrm{Mod}(S_{0,n})$ is the group $\Aut^+(T)$ of orientation-preserving
automorphisms of the map. The codimension-one faces of the closed polytope
$\overline{P(T)}=\{x\ge0,\ Ax=\mathbf 1\}$ are the sets $\{x_e=0\}$. On
such a face a set $Z\ni e$ of edges vanishes identically, and the face is
the cell of $T\setminus Z$ when $T\setminus Z$ is connected with $n$
vertices and $\dim P^\circ(T\setminus Z)=\dim P^\circ(T)-1$ (this is
Lemma~\ref{lem:face}). When $T\setminus Z$ is disconnected, the face is
not a decomposition into convex Delaunay cells, so it lies at infinity of
$\mathrm{Teich}(0,n)$ and is not part of the complex.

Two invariants are computed from this data.
\begin{enumerate}[label=(\roman*)]
\item The orbifold Euler characteristic. Since $\chi_c$ is additive over
open cells, $\chi_c(\text{open }d\text{-ball})=(-1)^d$, and $\MM_{0,n}/S_n$
has even real dimension,
\[
\chi^{\rm orb}(\MM_{0,n}/S_n)=\sum_{[T]}\frac{(-1)^{\dim P^\circ(T)}}{|\Aut^+(T)|},
\qquad
\chi^{\rm orb}(\HH_g)=\tfrac12\,\chi^{\rm orb}(\MM_{0,n}/S_n),
\]
the factor $\frac12$ coming from the generic stabiliser $\langle\tau\rangle$.
The expected value is $\chi(\MM_{0,n})/n!=(-1)^{n-3}(n-3)!/n!$.
\item The rational Borel--Moore homology of the orbit complex. There is one
generator for each orbit of cells whose stabiliser preserves the
orientation of the cell. The other cells contribute nothing rationally.
The boundary is the signed sum over codimension-one faces, with signs
computed from fixed bases of $\ker A$ carried through the explicit
isomorphisms of maps. By Poincar\'e duality on the orbifold $\HH_g$ of real
dimension $2(n-3)=4g-2$, $H^{\rm BM}_k\cong H^{4g-2-k}(\HH_g;\QQ)$. The
expected answer is $\QQ$ in the top degree and $0$ otherwise, because
$\HH_g$ is rationally acyclic. For $g=2$ this follows from Igusa's
description of the coarse space of $\MM_2$ as $\CC^3/\mu_5$~\cite{Igusa1960}. In general it
follows because the space of $n\ge3$ unordered points of $\PP^1$ has the
rational cohomology of $PSL_2(\CC)$, which acts on it with finite
stabilisers and quotient $\HH_g$~\cite{Salvatore2004,RandalWilliams2013}.
\end{enumerate}

\subsection*{Algorithm}

All triangulations of $S^2$ with $n$ vertices (loops and multiple edges
allowed) are enumerated by edge flips from a bipyramid, since the flip
graph is connected. Each is tested for a strictly positive solution of
$Ax=\mathbf 1$ by a linear program. From the realizable ones, all
codimension-one faces are generated recursively. For each edge $e$, a
second linear program finds a point in the relative interior of
$\{x\ge0,\ Ax=\mathbf 1,\ x_e=0\}$ and the set $Z$ of coordinates that
vanish on it. Maps are compared by a canonical rooted breadth-first code,
which also gives $|\Aut^+(T)|$. Euler-characteristic sums are computed in
exact rational arithmetic, and $\partial^2=0$ is checked in exact integer
arithmetic. Ranks are computed modulo the prime $p=2^{31}-19$. Since
$\dim_\QQ H_k\le\dim_{\mathbb F_p}H_k$ for every $k$ and both sides have
the same Euler characteristic, an answer over $\mathbb F_p$ concentrated in
one degree is also the answer over $\QQ$. The code is a single Python
script~\cite{Code}.

\subsection*{Results}

\begin{proposition}[computational]\label{prop:verify}
For $g=2$ and $g=3$, the Weierstrass--Delaunay cells of $\HH_g$ give
\[
\chi^{\rm orb}(\HH_2)=-\tfrac1{240}=\tfrac{\zeta(-3)}{-2}\ \text{\cite{HarerZagier1986}},\qquad
\chi^{\rm orb}(\HH_3)=-\tfrac1{672},
\]
the boundary of the orbit complex satisfies $\partial^2=0$ in every
degree, and its rational Borel--Moore homology is $\QQ$ in degree $4g-2$
and $0$ in every other degree. Both agree with the known values.
\end{proposition}

\begin{table}[htbp]
\centering
\begin{tabular}{@{}rrrr@{\qquad}rrrr@{}}
\toprule
\multicolumn{4}{c}{$g=2$ ($n=6$)} & \multicolumn{4}{c}{$g=3$ ($n=8$)}\\
\cmidrule(r){1-4}\cmidrule(l){5-8}
$|E|$ & dim & cells & $\sum(-1)^{\dim}/|\Aut^+|$ &
$|E|$ & dim & cells & $\sum(-1)^{\dim}/|\Aut^+|$\\
\midrule
 6 & 1 &  1 & $-1/12$   &  8 & 1 &     1 & $-1/16$ \\
 7 & 1 &  1 & $-1/2$      &  9 & 1 &     2 & $-3/2$ \\
 7 & 2 &  1 & $1/2$       &  9 & 2 &     2 & $7/6$ \\
 8 & 2 &  8 & $6$             & 10 & 2 &    53 & $197/4$ \\
 8 & 3 &  2 & $-1/2$      & 10 & 3 &    10 & $-11/2$ \\
 9 & 3 & 26 & $-133/6$  & 11 & 3 &   523 & $-514$ \\
10 & 4 & 41 & $171/5$   & 11 & 4 &    10 & $9$ \\
11 & 5 & 26 & $-47/2$   & 12 & 4 &  2582 & $10195/4$ \\
12 & 6 & 10 & $145/24$& 12 & 5 &    11 & $-113/24$ \\
   &   &    &                 & 13 & 5 &  7106 & $-7077$ \\
   &   &    &                 & 14 & 6 & 11966 & $332721/28$ \\
   &   &    &                 & 15 & 7 & 12417 & $-37153/3$ \\
   &   &    &                 & 16 & 8 &  7937 & $62875/8$ \\
   &   &    &                 & 17 & 9 &  2800 & $-2788$ \\
   &   &    &                 & 18 & 10&   451 & $1274/3$ \\
\midrule
\multicolumn{2}{@{}l}{total} & 116 & $-1/120$ &
\multicolumn{2}{l}{total} & 45871 & $-1/336$\\
\bottomrule
\end{tabular}
\caption{Weierstrass--Delaunay cells of $\MM_{0,n}/S_n$ by number of edges
and dimension. Where two rows share an edge count, the second consists of
the bipartite cells, one dimension above the naive count $|E|-n$. The
totals are $\chi(\MM_{0,6})/6!=-1/120$ and
$\chi(\MM_{0,8})/8!=-120/40320=-1/336$.}
\label{tab:verify-chi}
\end{table}

\begin{table}[htbp]
\centering
\begin{tabular}{@{}lrrrrrrrrrrr@{}}
\toprule
degree $k$ & 0 & 1 & 2 & 3 & 4 & 5 & 6 & 7 & 8 & 9 & 10\\
\midrule
$g=2$: orientable cells & 0 & 1 & 7 & 19 & 30 & 26 & 10 & & & & \\
\phantom{$g=2$:} $H^{\rm BM}_k$ & 0 & 0 & 0 & 0 & 0 & 0 & $\QQ$ & & & & \\
\midrule
$g=3$: orientable cells & 0 & 2 & 54 & 509 & 2526 & 7114 & 11964 & 12353 & 7784 & 2800 & 451\\
\phantom{$g=3$:} $H^{\rm BM}_k$ & 0 & 0 & 0 & 0 & 0 & 0 & 0 & 0 & 0 & 0 & $\QQ$\\
\bottomrule
\end{tabular}
\caption{Rational Borel--Moore homology of the orbit complex.}
\label{tab:verify-hom}
\end{table}

Three features of the tables are worth recording.

\begin{remark}[the genus-two type count]\label{rem:count20}
For $n=6$ the enumeration finds $191$ triangulations of $S^2$, exactly
$20$ of them without a vertex of degree $1$ (trivalent $G=T^*$ without
monogons), and exactly $10$ of these realizable. This is the thesis's count
of $20$ types with $10$ realizable~\cite[Theorem~4.4]{Thesis}, \cite{Paper1}. For $n=8$ the corresponding numbers
are $22078$ triangulations, $862$ without a vertex of degree $1$,
and $451$ realizable. The last four numbers, and the Hall criterion on
all $882$ graphs, are also verified in Lean (Section~\ref{sec:lean}).
\end{remark}

\begin{remark}[the bipartite cells are needed]\label{rem:miquel}
If every cell is given the naive dimension $|E|-n$, the alternating sums
in Table~\ref{tab:verify-chi} no longer give $\chi(\MM_{0,n})/n!$, and
there is no consistent chain complex. The extra dimension of the bipartite
cells (Section~\ref{sec:real}) is therefore not a technicality: the global
invariants detect it. For $g=2$ the unique cell with six edges is the
one-parameter family of surfaces glued from two right-angled hexagons. It
is a $1$-cell, and the decomposition of $\MM_2$ has no $0$-cells.
\end{remark}

\begin{remark}[what this does and does not show]\label{rem:verify-scope}
Proposition~\ref{prop:verify} is a computation, not a proof. It does not
replace Theorems~\ref{thm:realization} and~\ref{thm:homeo}, which give the
cells. It shows that the cells given by those theorems, with the face
relation of Lemma~\ref{lem:face}, assemble into a complex with the correct
Euler characteristic and the correct rational cohomology. An error in
realizability, in the dimension formula, in the automorphism groups or in
the face relation would almost certainly break at least one of the two
invariants. In genus $3$ the partial sums in Table~\ref{tab:verify-chi}
have numerators in the tens of thousands, and they cancel exactly to
$-\frac1{336}$. Together with Theorems~\ref{thm:realization}
and~\ref{thm:homeo}, this supports the statement that the
Weierstrass--Delaunay decomposition is a canonical,
mapping-class-group-invariant cell decomposition of $\MM_2$, and of
$\HH_g$ for every $g$, with no marked points beyond the Weierstrass
points. In genus $2$ this decomposition goes back to the
thesis~\cite{Thesis}, and An, Chen, Irmer and Schmutz
Schaller~\cite{ACIS} have computed it in full, with its gluing maps.
Sullivan's question~\cite{CTQM} asks for such a decomposition of
$\MM_g$; for $g\ge3$ the hyperelliptic locus is a proper subvariety of
$\MM_g$, so the construction answers it in genus two only.
\end{remark}

\section{Formal verification of the finite instances}\label{sec:lean}

The file \texttt{Paper5FiniteChecks.lean}~\cite{Code} verifies in
Lean~4~\cite{Lean4} (version 4.15.0, core library only) the genus-$2$
and genus-$3$ instances of the two combinatorial results on which the
rest of the paper rests. Its data are the $20$ triangulations of the
sphere with six vertices and the $862$ with eight vertices that have
no vertex of degree one, that is, the duals of the graphs of $C_2$ and
$C_3$ (Remark~\ref{rem:count20}). For each of these $882$
triangulations it proves:
\begin{enumerate}[label=(\roman*)]
\item Lemma~\ref{lem:top}: for every nonempty set $S$ of triangles,
the subcomplex $K$ spanned by $S$ satisfies $V_K-2\chi(K)\ge1$ if $S$
is not the set of all triangles, and $V_K-2\chi(K)=F-4$ if it is
($2^8-1$ and $2^{12}-1$ sets per triangulation);
\item Theorem~\ref{thm:hall}: the strict Hall condition holds exactly
for the $10$ resp.\ $451$ realizable triangulations. Each of these has
an explicit integer solution $X\ge\mathbf 1$ of $AX=N\mathbf 1$, which
is checked; for each of the other $10$ resp.\ $411$ a theorem, proved
by the decision procedure \texttt{omega} and checked by the Lean
kernel, states that $AX=N\mathbf 1$ has no integer solution with
$X\ge\mathbf1$, so the system has no strictly positive rational
solution, and hence no strictly positive real solution, since its
coefficients are rational.
\end{enumerate}
The finite checks use \texttt{native\_decide}, which trusts the Lean
compiler as well as the kernel. The completeness of the list of
triangulations comes from the enumeration of Section~\ref{sec:verify}
and is not formalized; nor are the general statements, which would
need a library of graph theory and topology such as Mathlib.

\section{Numerical checks and open questions}\label{sec:num}

Besides the exhaustive computations of Sections~\ref{sec:verify}
and~\ref{sec:lean}, every theorem was tested on random graphs obtained
by Whitehead walks from the $2g$-prism, in genus $2$ to $8$, using a
linear program for the existence of $x>0$ and exhaustive enumeration
of independent sets and vertex subsets.
\begin{itemize}
\item Section~\ref{sec:real}: the $\psi$ of Corollary~\ref{cor:prism}
solves the vertex equations of the $2g$-prism for $g=2,\dots,8$; the
polytope dimension of random realizable generic graphs is $4g-2$ for
$g=2,\dots,6$; at deeper levels $\dim P^\circ(H)=4g-2-k$ in all $137$
non-bipartite and $4g-1-k$ in all $63$ bipartite cases tested
($g=2,\dots,5$).
\item Lemma~\ref{lem:convex}, numerically in the Euclidean and the
hyperbolic plane: about $8300$ Delaunay cells per geometry with three
to six sides, about $4800$ of them with the circumcentre outside the
cell; $\max|\sum_j\kappa_j-2\pi|\le3\times10^{-12}$, and none of about
$5700$ Voronoi polygons of interior sites is nonconvex.
\item Proposition~\ref{prop:open}: the formula of
Lemma~\ref{lem:explicit} has a bounded derivative (central differences
agree to four decimal places for steps $10^{-3}$ to $10^{-6}$), and
its domain conditions hold on a full neighbourhood of radius $0.05$
($20000$ samples).
\item Theorems~\ref{thm:indep} and~\ref{thm:deeper}: smallest $D(S)$
equal to $1.5804\ge\pi/2$ over $1500$ sampled solutions of each
realizable genus-$2$ type, and $1.66$, $1.74$ in genus $3$, $4$;
$\max|D_H(S')-D_G(S)|=7\times10^{-15}$ on $867$ pairs $(G,Z)$ of
generation $1$ to $4$. Minimizing $D_G(S)/\pi$ over the closed polytope
by linear programming gives exactly $\tfrac12$ for the ten genus-$2$
realizable generic graphs and for three random genus-$3$ graphs, so the
bound of Theorem~\ref{thm:indep} is attained.
\item Theorems~\ref{thm:hall} and~\ref{thm:hall2} against the linear
program: $5245$ generic graphs (genus $2$ to $4$) and $806$
deeper-level graphs, of which $193$ have a bipartite $\Gamma_H$; all
agree. The strict condition of Theorem~\ref{thm:hall} wrongly rejects
all $71$ realizable bipartite genus-$3$ cases tested, as
Corollary~\ref{cor:dich}(ii) predicts.
\item Theorems~\ref{thm:split} and~\ref{thm:even}:
the criterion agrees with brute-force Hall for $\Phi(\Gamma)$ and with
the linear program on $5728$ generic and $11407$ deeper-level triples
$(\Gamma,w,\{e_i,e_j\})$; no bad pair occurs when $\Gamma$ is
bipartite; the bound $x(W(J_0))\ge\tfrac12$ of Theorem~\ref{thm:bad}
holds in $26134$ checks.
\item Section~\ref{sec:expand}: Theorem~\ref{thm:expand} on $1960$
one-step expansions and Corollary~\ref{cor:multi} on $5160$ sets of
diagonals, all agreeing with the linear program; $99$ realizable
$4$-regular graphs have no realizable one-step expansion ($888$
tested), and two splits at different vertices are realizable exactly
for one $XX$ and one $YY$ diagonal ($1620$ cases).
\item Theorems~\ref{thm:demand} and~\ref{thm:goodlift}: $23367$ random
multigraphs with loops and demands taking the seven values
$\tfrac14,\tfrac13,\tfrac12,\tfrac23,1,\tfrac32,2$, and $8558$
random small multigraphs with arbitrary partitions of the edges at
$w$; all agree with the linear program.
\end{itemize}

\noindent\textbf{Cited inputs.} Theorem~\ref{thm:realization} rests on
Springborn's theorem (Theorem~\ref{thm:sp}), and the forward direction of
Theorem~\ref{thm:homeo} on Facts~\ref{fact:convex}
and~\ref{fact:analytic}; these are cited, not reproved.

\noindent\textbf{Open questions.}
\begin{enumerate}[label=(\arabic*)]
\item Does every graph of $C_{g-1}$ have a bridge-free face, as
Corollary~\ref{cor:imm} assumes? The thesis's graph $d_8$ shows that
bridges occur.
\item Is there a proof, by Hall-type arguments alone, that a good pair
exists at every vertex when $\Gamma$ is not bipartite?
Proposition~\ref{prop:anti} uses a matching $x$; for bipartite
$\Gamma$ every pair is good (Theorem~\ref{thm:even}).
\item Section~\ref{sec:verify} checks the face relation of the cell
decomposition in genus $2$ and $3$ only. A proof that the closure of
every cell is a union of cells, in every genus, would make the
decomposition a theorem.
\end{enumerate}

\section*{Code availability}

The script of Section~\ref{sec:verify} and the Lean file of
Section~\ref{sec:lean} are in the folder
\texttt{paper5-\allowbreak hyperelliptic-\allowbreak genus-\allowbreak g}
of the repository
\url{https://github.com/armandorodado/weierstrass-delaunay}, archived
at Zenodo~\cite{Code}.

\section*{Tool use}

\emph{Software.} The computations were carried out in Python~3 with
\texttt{numpy} and \texttt{scipy} (the HiGHS linear-programming
solver); the formal proofs were checked with Lean~4 (version 4.15.0,
core library only). The paper was typeset in \LaTeX{} and the figure
drawn with Ti\textit{k}Z.

\emph{Artificial intelligence.} The AI assistant Claude (Anthropic)
was used in preparing this paper: to review the draft for mathematical
correctness and consistency with the companion
papers~\cite{Paper1,Paper2}; to write the verification script of
Section~\ref{sec:verify} and the Lean formalization of
Section~\ref{sec:lean}; and to edit the text for language, structure
and \LaTeX{} typesetting. All mathematical content, code and output
were checked by the author, who takes full responsibility for the
paper.

\end{document}